\documentclass[11pt,reqno]{amsart}
\usepackage[a4paper,textwidth=156mm,textheight=232mm,centering,headheight=14pt,headsep=15pt]{geometry}
\usepackage{amssymb}
\usepackage[english]{babel}
\usepackage{booktabs}
\usepackage{url}
\usepackage[protrusion=true,expansion=true]{microtype}
\newtheorem{theorem}{Theorem}[section]
\newtheorem{proposition}[theorem]{Proposition}
\newtheorem{lemma}[theorem]{Lemma}
\newtheorem{corollary}[theorem]{Corollary}
\theoremstyle{definition}
\newtheorem{example}[theorem]{Example}
\numberwithin{equation}{section}
\newcommand{\F}{\mathbb F}
\newcommand{\Z}{\mathbb Z}
\newcommand{\B}{\mathcal B_q(m)}
\newcommand{\Ctot}{\mathcal C_q(m)}
\newcommand{\E}{\mathcal E}
\newcommand{\I}{\mathcal I}
\newcommand{\D}{\mathcal D}
\newcommand{\cost}{\mathsf M}
\newcommand{\ph}{\varphi}
\DeclareMathOperator{\ord}{ord}
\DeclareMathOperator{\rad}{rad}
\DeclareMathOperator{\lcm}{lcm}
\DeclareMathOperator{\Tr}{Tr}
\DeclareMathOperator{\Min}{Min}

\ifdefined\pdfglyphtounicode
  \pdfglyphtounicode{parenleftbig}{0028}
  \pdfglyphtounicode{parenrightbig}{0029}
  \pdfglyphtounicode{parenleftBig}{0028}
  \pdfglyphtounicode{parenrightBig}{0029}
  \pdfglyphtounicode{parenleftbigg}{0028}
  \pdfglyphtounicode{parenrightbigg}{0029}
  \pdfglyphtounicode{parenleftBigg}{0028}
  \pdfglyphtounicode{parenrightBigg}{0029}
\fi
\usepackage{hyperref}
\usepackage{bookmark}
\hypersetup{hidelinks,bookmarksnumbered=true,bookmarksopen=false,
  pdfauthor={Hongfeng Wu and Li Zhu},
  pdftitle={Deterministic quasi-linear factorization of X\string^n-1 over fixed finite fields},
  pdfkeywords={finite fields, cyclotomic polynomials, deterministic factorization, Frobenius orbits, power projection, power substitutions, Galois rings}}
\newcounter{method}

\begin{document}
\lefthyphenmin=2 \righthyphenmin=3
\emergencystretch=1.5em
\raggedbottom
\title[Deterministic factorization of $X^n-1$]{Deterministic quasi-linear factorization of $X^n-1$ over fixed finite fields}
\author{Hongfeng Wu}
\address{College of Science, North China University of Technology, Beijing, China}
\email{whfmath@gmail.com}
\author{Li Zhu}
\address{School of Mathematical Sciences, Guizhou Normal University, Guiyang, China}
\email{lizhumath@pku.edu.cn}
\date{December 29, 2026}
\begin{abstract}
For a fixed finite field $\mathbb F_q$ of characteristic $p$, write
$n=p^\nu m$ with $p\nmid m$. We compute every monic irreducible
factor of $X^n-1$, its multiplicity and a compatible cyclotomic
coset representative deterministically in
$O_q(m\log^3(2m)\log\log(4m))$ field operations. A search among
translates of a set of primitive roots reduces the number of
candidate Frobenius orbits by at least half at each step. Once one
orbit is known, a single polynomial division supplies a period
whose subsequences recover all factors, including those in proper
subfields. Writing each factor as $G(X^h)$ with $h$ maximal, let
$B$ be the sum of the degrees of the distinct $G$. We prove that
the least common length for these substitutions is $O(B)$ and
obtain the same field operation bound with $m$ replaced by $B$
for shared output. Integer processing is counted separately.
Over Galois rings, one lift per distinct core gives the local
blocks with the same residue labels, including when $p\mid n$.
Experiments compare the algorithm with general factorization in
FLINT and cyclotomic factorization in PARI/GP.
\end{abstract}
\maketitle

\section{Introduction}\label{sec:intro}
Let $q=p^a$ with $p$ prime, and write $n=p^\nu m$ with $p\nmid m$.
Since $X^n-1=(X^m-1)^{p^\nu}$, the distinct irreducible factors
have total degree $m$. Our first goal is to compute the entire list
in time quasi-linear in this degree, with a deterministic worst-case
bound. We also want to identify which powers of a single primitive
root belong to each factor. This information determines the defining
sets of cyclic codes.

All factors are monic. Write $\Min_K(x)$ for the minimal polynomial
of $x$ over $K$. With respect to a primitive $m$th root $\alpha$,
the label of $\Min_{\F_q}(\alpha^i)$ is the least nonnegative
member of the $q$-cyclotomic coset $C_i=\{q^ji\bmod m:j\ge0\}$.
We use the same $\alpha$ for every label. Put
$L_n=\lceil\log_2(2n)\rceil$. We separate field operations
(including equality tests) from integer work on a random-access
machine. The field count includes the constant overhead per
arithmetic step, including operand access. The additional word
count covers preprocessing, explicit index maps and output
bookkeeping. Arithmetic on word-sized integers, including
division with remainder, has unit cost. Section~\ref{sec:cost}
gives the precise word sizes and the integer preprocessing.

\begin{theorem}[Dense output]\label{thm:dense}
For fixed $\F_q$, given $n\ge1$, one can deterministically compute
the dense coefficient arrays of the distinct irreducible factors
of $X^n-1$, their common multiplicity and their labels. The algorithm
specifies $\alpha$ by a defining polynomial and requires no auxiliary
roots of unity or factorization of $n$ as input. It uses
\[
       O_q\big(m\log^3(2m)\log\log(4m)\big)
\]
operations in $\F_q$ and $O(m\log^2(2m)+L_n)$ additional operations
on words of $O(L_n+\log(2q))$ bits.
\end{theorem}

\subsection{One orbit and one period}
For $d$ prime to $p$, the irreducible factors of the cyclotomic
polynomial $\Phi_d$ form a set $\I_d$ of size $\ph(d)/t_d$, where
$t_d=\ord_d(q)$ is their common degree and $\ph$ is Euler's
function. We use $1$ for all orders modulo $1$. Two features of $X^m-1$ let us avoid
splitting each of these sets separately.

First, the group $(\Z/m\Z)^\times/\langle q\rangle$ acts regularly
on the primitive Frobenius orbits. While several orbits remain, a sequence
of unions of translates finds two candidates in different orbits
related by a known power.
If the corresponding translation stabilizes the entire candidate
set, a second search finds a separating orbit sum. Either case
leaves at most half the candidate orbits. This gives one member
of $\I_m$ without a random choice.

Second, let $\alpha$ be a root of this member. The constant
coordinate of $\alpha^j$ in the power basis has period dividing $m$.
One exact division computes the entire period. For each coset,
sampling at multiples of its label recovers its polynomial from
twice as many terms as its degree. The constant coordinate takes
the value one at the identity, even on a subfield on which the
ambient trace vanishes. Thus at most $2m$ samples suffice in total.
Sections~\ref{sec:one} and~\ref{sec:period} prove
Theorem~\ref{thm:dense} independently of the arithmetic estimates
for shared output.

\subsection{Sharing coefficients by power substitution}

Can we save work when several factors arise from the same
polynomial by power substitution? Over $\F_2$, for example,
\begin{equation}\label{eq:ternary}
 X^{3^k}-1=(X+1)\prod_{i=0}^{k-1}
    (X^{2\cdot3^i}+X^{3^i}+1),\qquad k\ge1 .
\end{equation}
Here $X+1$ and $X^2+X+1$ suffice to describe all $k+1$ factors.
For squarefree $m$, no factor admits a nontrivial power
substitution (Proposition~\ref{prop:layer}).

For each monic irreducible factor $f$ put
\[
 h(f)=\gcd\{i>0:[X^i]f\ne0\},\qquad
 f(X)=G_f(X^{h(f)}).
\]
Thus $h(f)$ is the largest substitution exponent. The \emph{core}
$G_f$ is irreducible and $h(G_f)=1$. For the set $\mathcal G$ of
distinct cores put
\[
 B=\B=\sum_{G\in\mathcal G}\deg G,\qquad
 \Ctot=\sum_{f\mid X^m-1}^{\rm irr}\deg G_f ,
\]
where $f$ runs over the distinct monic irreducible factors.
The first sum counts coefficient entries when distinct factors
share identical cores. The second counts them when each factor
has its own array. Both include zeros and omit the leading ones.
They correspond to $U$ and $W$ in~\cite[Appendix~A]{ZW}.

The \emph{order} of $f$ is the multiplicative order of any of its
roots. Write $\rad(d)$ for the product of the distinct primes
dividing $d$ and put $r_d=\ord_{\rad(d)}(q)$, with
$\rad(1)=1$. Define
\begin{equation}\label{eq:w}
 w_d=\begin{cases}
 2r_d,&8\mid d\ \text{and}\ q^{r_d}\equiv3\pmod4,\\
 r_d,&\text{otherwise},
 \end{cases}
 \qquad e_d=\gcd(d,q^{w_d}-1).
\end{equation}
The core orders form the set
$\E(m)=\{e\mid m:t_e=w_e\}$. For each $e\in\E(m)$ the admissible
exponents for every $G\in\I_e$ are the divisors of a single integer
$H_e$, given in Section~\ref{sec:core}.

\begin{theorem}[Shared output]\label{thm:main}
For fixed $\F_q$ there is a deterministic algorithm that, given
$n\ge1$, computes the complete irreducible factorization
\begin{equation}\label{eq:output}
 X^n-1=\left(\prod_{e\in\E(m)}\prod_{G\in\I_e}
                  \prod_{h\mid H_e}G(X^h)\right)^{p^\nu}.
\end{equation}
The factors inside the parentheses are distinct and
$h(G(X^h))=h$. The algorithm returns the multiplicity, the
pairs $(e,H_e)$ and the coefficient arrays of the cores grouped
by order. It specifies a primitive $m$th root $\alpha$ by a
defining polynomial in the same representation. For each core
$G$ of order $e$ it returns an integer $b_G$ such that the coset
of $G(X^h)$ relative to $\alpha$ has least representative
$mb_G/(eh)$ for every $h\mid H_e$.

No auxiliary roots of unity or extension fields are required as
input. Put $L=\lceil\log_2(2+B)\rceil$. The algorithm uses
$O_q(BL^3\log(2L))$ operations in $\F_q$. The additional
integer work, including preprocessing and index maps, takes
$O(BL_n^3)$ operations on words of $O(L_n+\log(2q))$ bits.
\end{theorem}

Storing $H_e$ avoids listing its divisors. In~\eqref{eq:ternary},
for instance, $B=3$ and $H_3=3^{k-1}$ for every $k\ge1$.
The field operation bound is therefore independent of $k$,
although the number of factors grows with $k$. The cost of reading
$n$ and computing the integer parameters still depends on $L_n$.
Section~\ref{sec:cost} gives these costs and treats varying~$q$.

The search will take place at a single length $R$, which can be
much smaller than $m$. The following theorem identifies this
length and compares it with the shared coefficient count.

\begin{theorem}[Least common length]\label{thm:density}
Let $R=e_m$. For $S\ge1$, every irreducible factor of $X^m-1$
can be obtained by a power substitution in an irreducible factor
of $X^S-1$ if and only if $R\mid S$. There is an absolute
constant $c_0>0$ such that
\begin{equation}\label{eq:density}
 c_0R\le\sum_{\substack{v\mid R\\ w_v=w_R}}\ph(v)
       =\sum_{\substack{v\in\E(m)\\ t_v=t_R}}\ph(v)
       \le B\le R.
\end{equation}
\end{theorem}

Thus at least $c_0 R$ of the $R$th roots of unity have degree $t_R$ and
a minimal polynomial with substitution exponent one. Each order
$v$ carries weight $\ph(v)$ in this count. Dividing by $t_R$
shows that there are $\Theta(R/t_R)$ distinct cores of degree $t_R$.

\subsection{Relation to previous work}
For arbitrary dense polynomials of degree $D$ over a variable
prime field, the preprint~\cite{OAI} states a deterministic bit
bound polynomial in $(D+1)\log p$. Here we fix the field and
seek quasi-linear dependence on the output degree for a structured
family. No result from~\cite{OAI} is needed.

For binomials $X^m-c$ with $p\nmid m$ and $c\ne0$,
Harasawa, Sueyoshi, and Kudo~\cite{HSK} construct the Frobenius
fixed space deterministically. With probabilistic splitting they
obtain a bound of $\widetilde O(m\log q)$ field operations.
For $X^m-1$ we search deterministically on a single cyclotomic
layer, even when the answer includes many layers.

Berlekamp's fixed algebra~\cite{Ber} represents scalar-valued
functions on the irreducible factors. McEliece~\cite[Theorems~2
and~3]{McE} determined the rank of the common trace map and
showed that orbit sums separate distinct factors of $X^m-1$. Stein studied the
Berlekamp subalgebra and cyclotomy~\cite{Stein96,Stein01,Stein02}.
In particular, for prime index over a prime field,
\cite[Sections~3 and~4]{Stein01} recovers factors from traces.
Ivanyos, Karpinski, R\'onyai, and Saxena~\cite[Corollary~1.2]{IKRS}
use algebra automorphisms to obtain a nontrivial factor over
prime fields for cyclotomic indices with noncyclic unit group.
For prime fields, PARI/GP's \texttt{factormodcyclo} also provides
a probabilistic option for computing one factor~\cite{PARI}.
Our algorithm allows a noncyclic quotient of the unit group by
Frobenius and requires no factorization of its order. The key step in
Section~\ref{sec:one} finds an overlap between translates indexed
by \emph{distinct} quotient elements, using logarithmically many
union operations. It applies to any divisor of $\Phi_R$ containing
at least two orbits.

Wang, Ding, Yang, and Huang~\cite{WDYH} lift a single factor over
a residue ring. Their Propositions~1 and~2
use a common trace array with Newton identities when applicable
and quotient-ring linear algebra in the remaining cases. The
proof of their Theorem~5 charges an expected cost for randomized
seed discovery. For a prime field and length $m$ prime to $p$, their
bound~\cite[Theorem~5, (36)]{WDYH} includes an expansion term $O(mt_m)$ for
$p>t_m$ or $O(mt_m^2)$ for $p\le t_m$, in our notation. Their
algorithm also handles lifting to higher precision. For the field
case, once one factor of $\Phi_m$ is known, our recovery bound is
$O(\cost(m)\log(2t_m))$, with $\cost$ defined in Section~\ref{sec:one}.

Power projection followed by recurrence reconstruction is
classical. In particular, Shoup~\cite[Section~4 of the corrected preprint]{Shoup} observes
that the constant-coordinate functional suffices in a field.
For a binary example of decimation and recurrence reconstruction
see Sachs~\cite{Sachs}. In Section~\ref{sec:period} we use the
period of a root of unity to compute all the needed projections
by one exact division. We then charge the recurrence computations
to the degrees of the requested factors. This yields a bound for
the entire labelled output, including the deterministic construction
of the first factor.

For the shared representation we use the binomial criterion of
\cite[Corollary~5.2]{ZZLW} and the layer reduction of
\cite[Theorems~4.7 and~4.11]{ZW}. Theorems A.2 and A.3 of~\cite{ZW}
give a lifting bound assuming the residue factorizations and a
Las Vegas algorithm for unordered output, respectively. The
estimate~\eqref{eq:density} allows us to pay
for a single period at length $R$ and at most $2B$ samples from it. 
For explicit formulas and coset representatives see
\cite{BGO,Graner,ZLW}. The bounds here include finding
the initial polynomial, computing the coefficients over the given
field and assigning all the labels.

\subsection{Organization and computational comparison}
Sections~\ref{sec:core} and~\ref{sec:sieve} prove
Theorem~\ref{thm:density}. Section~\ref{sec:cost} gives the full
algorithm for shared output, proves Theorem~\ref{thm:main} and
treats a varying ground field. Appendix~\ref{sec:coeff} constructs
the coefficient used in that variant. Section~\ref{sec:shared-gr}
applies the fixed-field algorithm to Galois rings. Each core is
lifted once at its own order, preserving the residue labels
through all substitutions.

Section~\ref{sec:checks} compares dense output with FLINT and
PARI/GP. A separate comparison keeps all the labels and changes
only the method of finding the first factor. We also measure the
cost of deterministic halving when the preliminary tests leave
several orbits. The supplementary sections
(\ref{sec:trace}--\ref{sec:detail}) give
the simultaneous refinement algorithm, its projection and labelling
rules, a criterion for using only unit powers, and further
computational details. The proofs of Theorems~\ref{thm:dense}--\ref{thm:density}
use only Sections~\ref{sec:one}--\ref{sec:cost}.

\section{Isolating one primitive orbit}\label{sec:one}
In this section and the next, $R$ is \emph{any} positive integer
prime to $p$. The dense algorithm may take $R=m$ without using
Sections~\ref{sec:core} and~\ref{sec:sieve}. Put
\[
   F=X^R-1,\quad t=t_R,\quad k=\ph(R)/t,\quad
   \Lambda=\lceil\log_2(2R)\rceil,
\]
and $\cost(s)=s\log(2s)\log\log(4s)$ for $s\ge1$.
For algorithmic estimates we may take logarithms to base two.
By Cantor and Kaltofen~\cite{CK}, polynomial multiplication up to
degree $s\ge1$ costs $O(\cost(s))$ field operations. We use division
with remainder in $O(\cost(s))$ and extended gcd computations in
$O(\cost(s)\log(2s))$ operations~\cite[Chapters~9 and~11]{MCA}.
We will use $\cost(2s)=O(\cost(s))$ and the monotonicity of
$\cost(s)/s$.

For $R=1$ the search returns $X-1$. For $R>1$ write $U=(\Z/R\Z)^\times$,
$H=\langle q\bmod R\rangle$, and denote the primitive roots in
$\mu_R$ by $\Omega$. Here $\mu_R$ consists of all $R$th roots of unity in an algebraic closure. The set of $q$-orbits on $\Omega$ is a
regular $U/H$-set under powering. In particular all these orbits
have size $t$. We work with a monic divisor $g$ of $\Phi_R$ and
write $A\subseteq\Omega$ for its roots. The proofs use individual
roots to describe the computations. The algorithm represents $A$
by $g$ and never needs a root to implement a step.

\subsection{Representing sets}
Work in $\mathcal A=\F_q[X]/(F)$ and let $[i]_R$ denote the least
nonnegative residue of $i$. Evaluation on $\mu_R$ is injective
since $p\nmid R$. Write $\tau_b W=W(X^b)\bmod F$ for $b$ modulo
$R$. This is an endomorphism even for a nonunit $b$. It sends
position $i$ to $[bi]_R$, adding coefficients with the same
destination, in $O(R)$ operations. It is a permutation of the
positions for $b\in U$.

We use the indicator
\begin{equation}\label{eq:indicator}
       I_g=R^{-1}Xg'(F/g)\bmod F .
\end{equation}
Indeed $g'(F/g)=F'$ on $A$ and $xF'(x)=R$ there. On the other
roots of $F$ the complementary factor vanishes. For functions
with values in $\{0,1\}$ the intersection and union operations are
\[
           V\wedge W=VW,\qquad V\vee W=V+W-VW
           \quad\text{in }\mathcal A.
\]
In particular, $VW\ne0$ tests for an intersection. The support of
$\tau_b W$ is the inverse image under $x\mapsto x^b$ of the
support of $W$.

\subsection{A search among translates}
The distinction between covering the quotient and listing it
without repetition will matter in the next lemma.

\begin{lemma}\label{lem:overlap}
Suppose $g\mid\Phi_R$ has $s=\deg(g)/t>1$ irreducible factors.
Given $I_g$, one can deterministically find a $\delta\in U\setminus H$
such that $x,x^\delta\in A$ for some $x$. This takes
$O(\log(2k))$ products in $\mathcal A$, zero tests and power
substitutions, after $O(R\Lambda)$ word operations of preparation.
\end{lemma}
\begin{proof}
Start with $J=H$. Scan the residues in order. When a unit $b_i$
outside $J$ occurs, let $u_i$ be the least positive integer for
which $b_i^{u_i}\in J$, and replace $J$ by $\langle J,b_i\rangle$.
The cosets $b_i^jJ$ of the \emph{old} subgroup, $0\le j<u_i$,
are disjoint. Thus
\begin{equation}\label{eq:exactwords}
      \prod_i b_i^{j_i},\qquad 0\le j_i<u_i,
\end{equation}
represent $U/H$ exactly once, and $\prod_i u_i=k$. Compute
membership in the old subgroup by a Boolean array. Mark the new
cosets only after finding $u_i$. The sum of the subgroup sizes
is at most $2\ph(R)$, and the gcd tests in the scan cost
$O(R\Lambda)$ word operations.

Start at $I_g$. For each pair $(b,u)=(b_i,u_i)$ replace the
previous result $V$ by $Z_u=\bigvee_{j=0}^{u-1}\tau_{b^j}V$.
Starting at $Z_1=V$, read the binary expansion of $u$ after its
leading one and use
\begin{equation}\label{eq:or}
  Z_{2c}=Z_c\vee\tau_{b^c}Z_c,\qquad
  Z_{2c+1}=Z_{2c}\vee\tau_{b^{2c}}Z_1 .
\end{equation}
Keep the value at each node, references to its children and the
multiplier on the right edge. Share the computed node $Z_c$
between its two uses in~\eqref{eq:or}, retaining both edges.
Do not merge different expressions merely because their values
in $\mathcal A$ coincide. There are at most $2\sum_i\log_2 u_i=2\log_2 k$
unions. The powers used on the edges are updated by squaring
and multiplication. In the expansion without sharing, the two
children at each step use disjoint intervals of exponents.
Within a new interval the old words are multiplied by distinct
powers of $b_i$ modulo the old subgroup. Induction on the intervals
therefore gives distinct cosets in~\eqref{eq:exactwords} for
distinct leaves, even if their values are equal.

Test the product of the two operands at each union. If every
product were zero, the cardinalities would add at every node,
since each edge here acts by a permutation. The final support
would have size $k|A|=s\ph(R)>\ph(R)$, although contained in
$\Omega$. Stop at the first nonzero product.

Here is how to retrieve two leaves. At a node $N=L\vee\tau_b D$
with accumulated multiplier $v$, maintain
$(\tau_v N)W\ne0$ for a fixed target $W$. Test $(\tau_v L)W$.
If it is nonzero, take the left child with multiplier $v$.
Otherwise take the right child with multiplier $vb\bmod R$.
This maintains the invariant because $\tau_v$ preserves unions.
Descend first in the left operand with the whole right operand
as target, then in the right operand with the selected left leaf
as target. Start the second descent with the right-edge
multiplier, so its leaves include this translation. The two paths have total length $O(\log(2k))$.

The selected leaves $\tau_i I_g$ and $\tau_j I_g$ have a common
point $y$, with $iH\ne jH$. Thus $x=y^i$ and $x^\delta=y^j$
belong to $A$ for $\delta=ji^{-1}\bmod R$, as required. Only
$i,j$ are needed.
\end{proof}

\subsection{A separating power in the stabilizer case}
Define
\begin{equation}\label{eq:orbT}
             T=\sum_{v\in H} X^{[v]_R}\in\mathcal A .
\end{equation}
It takes values in $\F_q$ throughout $\mu_R$, since $T^q=T$
in $\mathcal A$. For every $\delta\in U\setminus H$ the two
monomial supports $H$ and $\delta H$ are disjoint. Consequently
$T-\tau_\delta T\ne0$ in $\mathcal A$. Its restriction to
$\Omega$ may nevertheless be zero.

\begin{lemma}\label{lem:witness}
Suppose $\delta\in U\setminus H$ and $I_g=\tau_\delta I_g\ne0$.
Given the prime divisors of $R$, one can find $u$ modulo $R$
such that $\tau_u T$ is nonconstant on $A$. The cost is
$O(\cost(R)(\Lambda+\log(2q)))$ field operations.
\end{lemma}
\begin{proof}
We only need nonvanishing somewhere on $\mu_R$ at this stage.
The polynomial $D=(T-\tau_\delta T)^{q-1}\bmod F$ is a nonzero
indicator since $F$ is squarefree and the difference takes values
in $\F_q$. We have $\tau_q D=D$. Use~\eqref{eq:or} starting at
$D$ with the unit pairs of Lemma~\ref{lem:overlap}, and then with
the pairs $(\ell,a_\ell+1)$ for $\ell^{a_\ell}\parallel R$.
The resulting union is
\[
                      \bigvee_{0\le j<R}\tau_jD .
\]
Indeed, $j$ is congruent to $dv$ for $d=\gcd(j,R)$ and a unit
$v$ modulo $R$. Lift $j/d$ modulo $R/d$ while imposing
$v\equiv1$ at primes absent from $R/d$. For $j=0$ take $d=R$
and $v=1$. The prime intervals supply $d$, and
\eqref{eq:exactwords} supplies $v$ up to $H$. Repetitions are
harmless for this union.

For every $x\in\Omega$, the powers of $x$ run through $\mu_R$,
so the union has value one on $\Omega$. Descend once with target
$I_g$. The invariant in Lemma~\ref{lem:overlap} uses preservation
of unions and hence remains valid for nonunit edges. Here we
use neither a cardinality identity nor the invertibility of $u$. The resulting
multiplier $u$ satisfies $I_g\tau_uD\ne0$. At some $x\in A$,
\[
             T(x^u)\ne T((x^\delta)^u).
\]
Both $x$ and $x^\delta$ belong to $A$. The extra intervals
contribute at most $2\sum_{\ell\mid R}\log_2(a_\ell+1)
\le2\log_2 R$ nodes. Computing $D$ by repeated squaring accounts
for the remaining term in the cost.
\end{proof}

\begin{example}\label{ex:49}
For $q=2$ and $R=49$, $H$ is the inverse image of $\{1,2,4\}$
modulo $7$, since $2$ has order $21$ modulo $49$. For $x\in\Omega$,
\[
        T(x)=(x+x^2+x^4)\sum_{j=0}^6x^{7j}=0,\qquad
        T(x^7)+T(x^{21})=\sum_{j=1}^6x^{7j}=1 .
\]
For $g=\Phi_{49}$ and $\delta=3$, all unit powers fail, whereas
$u=7$ separates the two orbits. This example concerns the arbitrary
length in Lemma~\ref{lem:witness}. With $m=49$ the reduction in
Section~\ref{sec:core} first changes the length to $7$. In fact
Theorem~\ref{thm:unit} shows why unit powers suffice
at a core order.
\end{example}

\begin{theorem}[Deterministic halving]\label{thm:half}
Let $g$ be a monic divisor of $\Phi_R$ with $\deg g>t$.
Given the prime divisors of $R$, one can deterministically find
a monic divisor $g_1$ of $g$ satisfying
\[
                0<\deg g_1\le\deg g/2,\qquad t\mid\deg g_1 .
\]
For fixed $q$ the cost is $O_q(\cost(R)\Lambda)$ field operations.
\end{theorem}
\begin{proof}
Obtain $\delta$ from Lemma~\ref{lem:overlap}. If
$I_g\ne\tau_\delta I_g$, the two supports have the same cardinality
and a nonempty proper intersection. Thus $\gcd(g,\tau_\delta I_g)$
selects a nonempty proper complement of that intersection in $A$.
Retain the smaller of the gcd and its cofactor, preferring the gcd
in a tie. Otherwise take $W=\tau_uT$ from Lemma~\ref{lem:witness}.
Among the nonconstant gcds
\begin{equation}\label{eq:fibregcd}
                         \gcd(g,W-c),\qquad c\in\F_q,
\end{equation}
choose one of least degree, breaking ties in a fixed order.
These gcds correspond to at least two nonempty fibers partitioning
$A$, so the chosen degree is at most $\deg g/2$. All the retained
sets are Frobenius stable and all their orbits have size $t$.

Forming $I_g$ takes one exact division, differentiation and a
constant number of products or reductions. Each product in
$\mathcal A$ costs $O(\cost(R))$. In the first branch reduce
$\tau_\delta I_g$ modulo $g$ before the gcd and obtain the
cofactor by exact division. In the other branch reduce $W$
modulo $g$ once before the scalar tests. For $d=\deg g$ the two lemmas and
the gcds cost in total
\begin{equation}\label{eq:round}
 O\big(\cost(R)(\Lambda+\log(2q))+q\cost(d)\log(2d)\big).
\end{equation}
This proves the assertion.
\end{proof}

The restriction to $\Phi_R$ is essential for the stopping rule.
For $q=2$ and $R=21$, the polynomial $(X^7-1)/(X-1)$ divides $F$
and has degree $t=6$. It is nevertheless the product of the
two cubics $X^3+X+1$ and $X^3+X^2+1$.

\subsection{Bounded preliminary tests}\label{sec:budget}
The following two shortcuts often avoid constructing the unions.
Their success rates play no role in the worst-case bound.
Fix an encoding of $\F_q$ starting with zero.

\smallskip
\noindent\emph{Testing candidates.}
A monic $P$ of degree $t$ belongs to $\I_R$ if and only if
\begin{equation}\label{eq:certify}
 X^R=1\bmod P,\qquad \gcd(P,X^{R/\ell}-1)=1
                      \quad\text{for every prime }\ell\mid R .
\end{equation}
Indeed $P$ then divides a squarefree polynomial and each root
has order $R$. Each of its irreducible factors already has degree
$t$. For fixed $q$ we try this when
$t\le\lfloor\log_2 R\rfloor+5$ and $q^t-1\le8R$, testing the
degree condition first. To test the second bound, stop computing
$q^t$ as soon as the running product exceeds $8R+1$. For $1\le j<\min(q^t,16t+4)$ use the
base-$q$ digits of $j$ as the lower $t$ coefficients, starting
at the constant term. Skip zero constant terms and, for $q=2$
and $t>1$, polynomials of even weight, which vanish at one.
The $O(t)$ candidates, $O(\Lambda)$ modular powers per candidate
and $O(\Lambda)$ multiplications per power, together with the gcds,
cost $\Lambda^{O(1)}$ field operations. In particular this is
$O_q(\cost(R))$. No factorization of $q^t-1$ is required.

\smallskip
\noindent\emph{Testing orbit sums.}
With $g$ initially $\Phi_R$, test $W=\tau_bT$ for at most
$3\lceil\log_2 k\rceil$ different unit cosets of $H$, ordered by
least representative. If $W\bmod g$ is constant, charge one test
and keep $g$. Otherwise use the smallest nonempty fiber
in~\eqref{eq:fibregcd}. Stop as soon as $\deg g=t$. The bound
counts all attempts, including failures.

\begin{proposition}\label{prop:seed}
For fixed $q$, given $R$ and its prime divisors, one can construct
a member of $\I_R$ deterministically in
$O_q(\cost(R)\Lambda\log(2k))$ field operations. At most
$O(R\Lambda)$ coefficient positions are needed for the saved
unions, excluding work space for polynomial arithmetic.
\end{proposition}
\begin{proof}
If $k=1$, return $\Phi_R$. Otherwise try~\eqref{eq:certify}.
If this fails or is skipped, apply the orbit sum tests and continue
on the surviving $g$ by Theorem~\ref{thm:half} until its degree
is $t$. Starting with $s$ remaining orbits, after $i$ such cuts
there are at most $\lfloor s/2^i\rfloor$. Hence at most
$\lfloor\log_2 s\rfloor$ cuts are needed. In particular, if
$u$ preliminary orbit sums were tried, each reduction and
the associated fiber tests cost at most $O_q(\cost(R)\Lambda)$,
even on a failure. Thus the bound refines to
\[
 O_q\big(\cost(R)\Lambda(1+u+\lfloor\log_2 s\rfloor)\big).
\]
The lists of representatives can be reused, and only the nodes
of the current cut need be stored.

For completeness, build $\Phi_R$ from $\Phi_1=X-1$ by adjoining
one prime power at a time. For $\ell\nmid v$ use
$\Phi_{\ell v}(X)=\Phi_v(X^\ell)/\Phi_v(X)$, then
$\Phi_{\ell^jv}(X)=\Phi_{\ell v}(X^{\ell^{j-1}})$.
The cost of a stage ending at $w=\ell^jv$ is $O(\cost(w))$.
The successive $w$ at least double, so their sum is at most
$2R$, giving $O(\cost(R))$ in total. This also covers $k=1$.
\end{proof}

\begin{example}\label{ex:1955}
For $q=2$ and $R=1955=5\cdot17\cdot23$, we have $t=88$ and
$k=16$. The tests at $1,3$ reduce the degree from $1408$ to
$440$ and then to $176$. The ten remaining tests at
$7,9,11,13,19,21,27,29,33,37$ are constant on this last set.
The search of Lemma~\ref{lem:overlap}, choosing the left child
whenever possible, gives $\delta=27$. Although $\tau_{27}T$
is constant on the set, $\tau_{27}I_g$ splits it into two
orbits of size $88$.
\end{example}

\section{One period for all labelled factors}\label{sec:period}
Fix $P\in\I_R$. In the proof put $E=\F_q[Y]/(P(Y))$ and
$\beta=Y\bmod P$. Write $\lambda:E\longrightarrow\F_q$ for the
constant coefficient in the power basis $1,\beta,\ldots,\beta^{t-1}$.
For $R=1$ take $P=Y-1$. The following construction needs neither a
table of elements of $E$ nor a separate modular composition for
each factor.

\begin{lemma}\label{lem:period}
Let $s_j=\lambda(\beta^j)$ and $P^*(Z)=Z^tP(Z^{-1})$.
The length-$R$ vector of projected powers is given by
\begin{equation}\label{eq:period}
       \sum_{j=0}^{R-1}s_jZ^j
           =(1-Z^R)-P(0)Z^t\,\frac{1-Z^R}{P^*(Z)} .
\end{equation}
It takes $O(\cost(R))$ field operations to compute this vector.
\end{lemma}
\begin{proof}
The identity $P(\beta)=0$ gives the recurrence with characteristic
polynomial $P$, and $s_0=1$, $s_j=0$ for $1\le j<t$. Hence
\[
 P^*(Z)\sum_{j\ge0}s_j Z^j=P^*(Z)-P(0)Z^t .
\]
Since $\beta^R=1$, multiplying $\sum_{j\ge0}s_jZ^j$ by $1-Z^R$
gives exactly its first $R$ terms. The division in~\eqref{eq:period} is
exact by reversing $P\mid X^R-1$, and the two leading terms cancel.
\end{proof}

\subsection{Recovering one polynomial}
We give the argument for projected powers explicitly to specify
the normalization, the direction of the recurrence and the stopping
rule. The use of the constant coordinate for an irreducible minimal
polynomial is the specialization in~\cite[Section~4 of the corrected preprint]{Shoup}.

\begin{lemma}\label{lem:recover}
Let $x=\beta^v$ have degree $d$ over $\F_q$. Put
$z_i=s_{[vi]_R}$ for $0\le i<2d$. The unique monic polynomial
$C(Z)=\sum_{j=0}^d c_j Z^j$ satisfying
\begin{equation}\label{eq:ann}
               \sum_{j=0}^d c_j z_{i+j}=0\qquad(0\le i<d)
\end{equation}
is $\Min_{\F_q}(x)$. It can be computed deterministically in
$O(\cost(d)\log(2d))$ field operations.
\end{lemma}
\begin{proof}
On $\F_q(x)$ the pairing $(u,v)\mapsto\lambda(uv)$ is nondegenerate. Indeed,
for $u\ne0$ take $v=u^{-1}$ in that same subfield to get
$\lambda(1)=1$. Its matrix in the power basis of $x$ is
$(z_{i+j})_{0\le i,j<d}$. Thus~\eqref{eq:ann} with $c_d=1$ has
a unique solution. Applying $\lambda$ to the multiples by $x^i$
of the minimal polynomial identity gives that solution. This proof
only uses $\lambda(1)=1$ and applies simultaneously to all the
subfields, even when $p\mid t/d$.

For the fast computation let
\[
 U(Z)=\sum_{i=0}^{2d-1}z_iZ^{2d-1-i}.
\]
Run extended Euclid on $r_{-1}=Z^{2d}$ and $r_0=U$, stopping at
the first $r_j$ of degree below $d$, with $\deg 0=-\infty$.
Write $r_i=A_i Z^{2d}+B_iU$. Starting with $B_{-1}=0,B_0=1$,
the quotient recurrence gives
$\deg B_i=2d-\deg r_{i-1}$ for $0\le i\le j$. Indeed the
quotient degree is the drop of the two previous remainder degrees
and the product with $B_{i-1}$ has degree strictly greater than
$\deg B_{i-2}$. In particular $B_j\ne0$ and $\deg B_j\le d$.
The coefficients of $Z^{2d-1-i}$ in $B_jU$ for $0\le i<d$
are exactly the left sides of~\eqref{eq:ann} for $B_j$.
They vanish. Nonsingularity rules out a nonzero solution of
degree less than $d$, so dividing $B_j$ by its leading coefficient
gives $C$.

We detail the half-gcd bound for this particular stopping rule.
For $(U_0,V)$ with $N=\deg U_0>\deg V$, request the Euclidean
matrix up to the first pair whose second entry has degree below $N-h$,
$0\le h\le N$. Return the identity if already there. If $r=N-2h>0$,
discard the lowest $r$ coefficients of both inputs, shift down by
$r$, and use threshold $h$ on the resulting pair $(E,G)$,
where $\deg E=2h>\deg G$. For every row $(A_i,B_i)$ producing
a short remainder $A_iE+B_iG$ from the second entry onward,
the same recurrence gives $\deg B_i=2h-\deg r_{i-1}\le h$
through the stopping step, with $r_{-1}=E$ here. Also
$\deg A_i<\deg B_i$ since the combination has degree below
$2h$. The initial row $(1,0)$ satisfies the degree bound as well.

Apply these rows to the original pair. Each result is the short
remainder shifted up by $r$, plus an error of degree strictly
below $r+h=N-h$. Thus the degree of every divisor used is
restored exactly by the shift. The next remainder still has
strictly smaller degree, even when its short version is zero.
The quotient recurrence therefore gives genuine Euclidean
divisions by uniqueness. Exactly the last second entry falls
below the restored threshold. The recursive call returns only the
matrix. Its caller applies this matrix to its own operands.

After truncation the first degree is at most $2h$. For $h>1$
first recurse with width $\lfloor h/2\rfloor$ and apply the matrix
to the current pair. If the second entry still
reaches the target threshold, do one Euclidean division with
remainder. Write $N'$ for the current first degree before the
first recursion, $D$ for the degree of the divisor in this
division and $\eta=N'-h$. If the new remainder has degree at least
$\eta$, recurse with width $D-\eta$. Since
$\eta<D<N'-\lfloor h/2\rfloor$, this width is positive and less
than $h-\lfloor h/2\rfloor$. For $h\le1$ at most one division
is needed. At a nontrivial node we retain only the leading
$2h+1$ coefficients when truncating. The matrices have entries
of degree at most $h$ by the same degree-drop formula, so all
matrix products, applications and the division cost $O(\cost(h))$. The child
widths sum to at most $h$ and are each at most $\lfloor h/2\rfloor$.
Since $\cost(s)/s$ is increasing, each level costs $O(\cost(d))$
at the top call $(N,h)=(2d,d)$. There are $O(\log(2d))$ levels.
\end{proof}

\begin{example}\label{ex:decimate}
Over $\F_2$ take $R=15$ and $P=Y^4+Y+1$.
Equation~\eqref{eq:period} gives the string $100010011010111$
in order starting at $s_0$. At step $v=5$ the first four samples
are $1,0,1,1$, which recover $X^2+X+1$. The trace from
$\F_{16}$ to $\F_2$ vanishes on $\F_4$, as also noted for this
step in~\cite[Proposition~2]{WDYH}. The constant coordinate
retains the information needed for the same recurrence computation.
\end{example}

\subsection{Simultaneous recovery by sampling}
\begin{proposition}\label{prop:batch}
Let $\mathcal V$ be a nonempty set of divisors of $R$ and put
$D=\sum_{e\in\mathcal V}\ph(e)$. Given $P\in\I_R$, the lists
$\I_e$ for $e\in\mathcal V$, with least coset representatives
relative to $\beta^{R/e}$, can be computed using
\[
        O\big(\cost(R)+\cost(D)\log(2t)\big)
\]
field operations and at most $2D$ accesses to the period for
recurrence reconstruction.
\end{proposition}
\begin{proof}
For $e>1$, scan the units modulo $e$ in increasing order, marking
the entire orbit of each first unmarked $b$. Its size is $d=t_e$.
The element $\beta^{(R/e)b}$ has order $e$ and degree $d$. Use
Lemma~\ref{lem:recover} with step $(R/e)b$ and record $(b,C)$.
Two such polynomials at the same order coincide precisely when
their exponents are in the same orbit. Different orders cannot
give the same polynomial. For $e=1$ record $(0,X-1)$.
Since $t_e\mid t$ and $\sum \deg C=D$ over the requested list,
\[
     \sum_C \cost(\deg C)\log(2\deg C)
         \le\cost(D)\log(2t).
\]
The sample bound follows from the same degree sum. The cost of
forming the period is paid just once.
\end{proof}

\newpage
\subsection{Completion of the dense algorithm}
\begin{proof}[Proof of Theorem~\ref{thm:dense}]
Strip powers of $p$ by repeated division in $O(L_n)$ word operations
and record $p^\nu$. If $m=1$ return $X-1$ with label zero and
$\alpha=1$. Otherwise set $R=m$. Trial division gives the prime
divisors of $R$, and successive multiplications by $q$ modulo $R$
give $t$. Compute one $P\in\I_R$ by Proposition~\ref{prop:seed}.
Take $\alpha=Y\bmod P(Y)$ and apply Proposition~\ref{prop:batch}
to all divisors of $R$, so $D=\sum_{e\mid R}\ph(e)=R$.
Multiplication by $R/e$ maps the representatives modulo $e$
in increasing order to those of order $e$ modulo $R$, and commutes
with multiplication by $q$ followed by reduction. This gives precisely
the required labels. The field operation count is
\[
  O_q\big(\cost(R)\Lambda\log(2k)+\cost(R)\log(2t)\big)
    = O_q\big(\cost(R)\Lambda\log(2k)\big),
\]
since $t\le R$ and $k\ge1$.

Enumerating the divisors and scanning their residues takes
$O(R\Lambda^2)$ word operations, since each gcd costs $O(\Lambda)$
and $\sum_{e\mid R}e\le R(1+\log R)$. The search uses
$O(\Lambda^2)$ substitutions on arrays of length $R$,
each requiring $O(R)$ index operations. This bound also covers
preparing the multiplier lists and indexing the samples.
Indexing internal to field arithmetic is charged to the corresponding
arithmetic operations.
\end{proof}

\section{Power substitutions and the least common length}\label{sec:core}
We count linear polynomials with nonzero constant term as binomials.

\subsection{Reduction of a cyclotomic layer}
\begin{lemma}\label{lem:bin}
Let $Q$ be a power of $p$ and let $\alpha\in\overline{\F}_p^\times$
have order $d$. Then $\Min_{\F_Q}(\alpha)$ is a binomial if and only if
\begin{equation}\label{eq:bin}
 \rad(d)\mid Q-1,\qquad \big(8\nmid d\ \text{or}\ Q\equiv1\pmod4\big),
\end{equation}
in which case it equals $X^u-\alpha^u$ with $u=d/\gcd(d,Q-1)$.
\end{lemma}
\begin{proof}
The least positive $i$ with $\alpha^i\in\F_Q$ is $u$. Hence
$v=[\F_Q(\alpha):\F_Q]\le u$, with equality precisely when the
minimal polynomial is a binomial. Indeed, a binomial gives
$\alpha^v\in\F_Q$, while $v=u$ forces the minimal polynomial to
be $X^u-\alpha^u$.

Suppose a prime $\ell\mid d$ does not divide $Q-1$. Then $\ell\mid u$
and the $\ell$th power map permutes $\F_Q^\times$. Writing
$\alpha^u=c^\ell$ gives a proper factor $X^{u/\ell}-c$ of
$X^u-\alpha^u$. If $8\mid d$ and $Q\equiv3\bmod4$, then $4\mid u$.
Since $4\mid Q+1$, every element of $\F_Q^\times$ is a fourth
power in $\F_{Q^2}$, which contains all fourth roots of unity.
Thus $\alpha^{u/4}\in\F_{Q^2}$ and $v\le2(u/4)<u$.

Conversely, assume~\eqref{eq:bin}. Let $\ell^j\parallel d$ and put
$c=v_\ell(Q-1)\ge1$.
For odd $\ell$, or for $\ell=2$ and $c\ge2$, the binomial expansion
gives $v_\ell(Q^i-1)=c+v_\ell(i)$. Indeed, raising to the $\ell$th
power increases the valuation by one and a power prime to $\ell$
preserves it. The order modulo $\ell^j$ is $\ell^{\max(0,j-c)}$.
For $\ell=2,c=1$, condition~\eqref{eq:bin} permits $j\le2$,
and the orders at $2$ and $4$ are $1$ and $2$, respectively.
The local orders are powers of distinct primes, so their least
common multiple is $u$.
\end{proof}

\begin{proposition}[Layer reduction]\label{prop:layer}
For $f\in\I_d$ and any root $\alpha$ of $f$ one has
\begin{equation}\label{eq:core}
 h(f)=h_d=\frac{t_d}{w_d}=\frac d{e_d},\qquad
 G_f=\Min_{\F_q}(\alpha^{h_d}).
\end{equation}
Moreover, $\rad(e_d)=\rad(d)$, $t_{e_d}=w_{e_d}=w_d$, and
$G\mapsto G(X^{h_d})$ is a bijection $\I_{e_d}\to\I_d$.
\end{proposition}
\begin{proof}
By Lemma~\ref{lem:bin} with $Q=q^s$, the first condition
in~\eqref{eq:bin} says that $r_d\mid s$. If $8\mid d$ and
$q^{r_d}\equiv3\bmod4$, the second condition requires $s/r_d$
to be even. Thus $f$ splits into irreducible binomials over
$\F_{q^s}$ exactly when $w_d\mid s$. Taking $s=t_d$ gives
$w_d\mid t_d$. Moreover, the conditions for $d$ imply those for
each divisor $v$ of $d$, so $w_v\mid w_d$.
Over $\F_{q^s}$ the $q^s$-power map gives $\gcd(t_d,s)$ cycles
of conjugates. As $s$ runs through multiples of $w_d$, the possible
cycle counts are $w_d j$ with $j\mid t_d/w_d$, attained at $s=w_d j$.
At $s=w_d$ the degree of $\alpha$ over $\F_{q^{w_d}}$ is
$t_d/w_d$, since $w_d\mid t_d$. By the lemma it is also
$d/e_d$. Denote this degree by $h$. Then
$\alpha^h\in\F_{q^{w_d}}$ and
\[
 t_d=[\F_q(\alpha):\F_q(\alpha^h)]\,[\F_q(\alpha^h):\F_q]
      \le h w_d=t_d .
\]
Hence $[\F_q(\alpha^h):\F_q]=w_d$. Substituting $X^h$ into
$\Min_{\F_q}(\alpha^h)$ gives a multiple of $f$ of the same degree,
hence $f$ itself.

Conversely, if $f=A(X^j)$, then $A$ is irreducible and
$[\F_q(\alpha^j):\F_q]=t_d/j$. The degree of $\alpha$ over
$\F_q(\alpha^j)$ is therefore $j$, so its minimal polynomial
there is $X^j-\alpha^j$. The splitting criterion gives
$w_d\mid t_d/j$, whence $j\mid h$. This proves~\eqref{eq:core}
for every $d$. The use of the binomial criterion here requires
only one conjugate, since the others are its Frobenius images.

By~\eqref{eq:bin}, every prime dividing $d$ divides $e_d$.
The element $\alpha^{h_d}$ has order $e_d$ and degree $w_d$.
The maximality just proved gives $h(G_f)=1$, since any further
substitution would multiply $h_d$. Applying the established
formula~\eqref{eq:core} at order $e_d$ gives $t_{e_d}=w_{e_d}$. The map $f\mapsto G_f$ is injective on
$\I_d$ because the exponent $h_d$ is fixed. The two sets have
the same cardinality, since $\ph(d)=h_d\ph(e_d)$ and
$t_d=h_dt_{e_d}$. Inverting this map proves the assertion.
\end{proof}

\subsection{Which substitutions occur?}
The cores are precisely the members of
$\bigcup_{e\in\E(m)}\I_e$. To recover all the substitutions of a
given core, we determine the fiber of $d\mapsto e_d$.
For $e\in\E(m)$ set $Q=q^{t_e}$. For primes $\ell\mid e$ put
\[
 c_\ell=\begin{cases}
 v_\ell(m/e),&v_\ell(e)=v_\ell(Q-1),\\
 0,&v_\ell(e)<v_\ell(Q-1).
 \end{cases}
\]
If $2\mid e$ and $Q\equiv3\bmod4$, replace $c_2$ by
$\min(c_2,1)$. Define $H_e=\prod_{\ell\mid e}\ell^{c_\ell}$,
including $H_1=1$.

\begin{lemma}\label{lem:fiber}
For each $e\in\E(m)$,
$\{d\mid m:e_d=e\}=\{eh:h\mid H_e\}$.
\end{lemma}
\begin{proof}
If $e_d=e$, then $w_d=t_e$ and $\gcd(d,Q-1)=e$.
By Proposition~\ref{prop:layer} each prime $\ell\mid d/e$
divides $e$. Since $v_\ell(d)>v_\ell(e)$, the gcd identity forces
$v_\ell(e)=v_\ell(Q-1)$. If $2\mid e$ and $Q\equiv3\bmod4$,
then $v_2(e)=1$ and $8\nmid d$ by~\eqref{eq:bin}. Thus $d/e\mid H_e$,
including the restriction at $2$. Conversely, for $h\mid H_e$ put
$d=eh$. Then $\rad(d)=\rad(e)$, $\gcd(d,Q-1)=e$ and
\eqref{eq:bin} holds for $d$ at $Q$. Hence
$w_e\mid w_d\mid t_e=w_e$, so $e_d=e$.
\end{proof}

\begin{proposition}\label{prop:storage}
Formula~\eqref{eq:output} holds with the indicated maximal exponents.
Let $N$ denote the number of distinct factors, and let $\tau(u)$
and $\sigma(u)$ denote the number and sum of the positive divisors
of $u$, respectively. Then
\begin{align}
 m&=\sum_{e\in\E(m)}\ph(e)\sigma(H_e),&
 N&=\sum_{e\in\E(m)}\frac{\ph(e)}{t_e}\tau(H_e),\label{eq:counts}\\
 \B&=\sum_{e\in\E(m)}\ph(e),&
 \Ctot&=\sum_{e\in\E(m)}\ph(e)\tau(H_e).\label{eq:storage}
\end{align}
Suppose that each factor is represented by an array for a monic
polynomial $A$ and an integer $j\ge1$, with decoding rule
$A(X^j)$. The minimum number of dense coefficient entries is
$\B$ if identical arrays can be shared, and $\Ctot$ if each
factor has its own array.
\end{proposition}
\begin{proof}
Lemma~\ref{lem:fiber} partitions the orders, and
Proposition~\ref{prop:layer} supplies the factors at each order.
The identity $X^n-1=(X^m-1)^{p^\nu}$ gives the multiplicity.
Each order $e$ contributes $\ph(e)/t_e$ cores of degree $t_e$,
and each $h\mid H_e$ multiplies their degrees by $h$. This gives
\eqref{eq:counts} and~\eqref{eq:storage}.

A separate array for $f$ has minimum length $\deg f/h(f)$.
Even with sharing, every core $G$ must occur unchanged, since
$G$ itself is a required factor and $h(G)=1$. The distinct cores
therefore require at least $B$ entries. The representation
in~\eqref{eq:output} attains both bounds.
\end{proof}

\subsection{A single common length}
\begin{proof}[Proof of the divisibility assertion in Theorem~\ref{thm:density}]
Since $w_d\mid w_m$ for $d\mid m$, we have $e_d\mid e_m=R$.
Proposition~\ref{prop:layer} gives $R\in\E(m)$ and $t_R=w_R=w_m$.
Thus $R$ is the largest element of $\E(m)$ under divisibility and
$\E(m)=\E(R)$, since membership for a given divisor is the
intrinsic condition $t_e=w_e$ and $e=e_e$ for a core order.
In particular, for $v=\gcd(d,R)$,
\[
 e_d\mid v\mid d,\qquad w_{e_d}\mid w_v\mid w_d .
\]
Since $w_{e_d}=w_d$, we have $w_v=w_d$ and
$e_v=\gcd(v,q^{w_d}-1)=e_d$.
Applying Proposition~\ref{prop:layer} twice gives
\begin{equation}\label{eq:lift}
    \I_d=\{g(X^{d/v}):g\in\I_v\}.
\end{equation}
If $R\mid S$, each such $g$ divides $X^S-1$. Conversely, any
member of $\I_R$ must occur unchanged, since its substitution
exponent is one. Its roots have order $R$, forcing $R\mid S$
even if $p\mid S$.
\end{proof}

For fixed $v\mid R$, comparing valuations gives
$\gcd(d,R)=v$ for precisely those $d\mid m$ of the form $vz$ with
\[
 z\mid\prod_{\substack{\ell\mid R\\v_\ell(v)=v_\ell(R)}}
              \ell^{v_\ell(m)-v_\ell(R)},
\]
since $\rad(m)\mid R$.
Some factors of $X^R-1$ may themselves admit nontrivial power
substitutions. For $q=2$ and $m=63$ one has $R=63$, but
$\Phi_9=X^6+X^3+1=\Phi_3(X^3)$ and $9\notin\E(m)$. Here $B=57$
and $\Ctot=59$.

\section{A uniform proportion of roots of full degree}\label{sec:sieve}
The primitive roots alone have density $\ph(R)/R$, which can
tend to zero even for squarefree $R$. To preserve $r_R$ it
suffices to retain selected prime divisors of $R$ in the order
of a root. The next lemma bounds the sum of their reciprocals.
We use the inclusion-exclusion form of Brun's pure
sieve~\cite[Section~1.11]{Ford}. In this section logarithms
are natural unless otherwise indicated.

\begin{lemma}\label{lem:sieve}
Let $\mathcal P$ be a finite set of pairs $(r,\ell)$ of primes
such that $r\mid\ell-1$ and the first coordinates are pairwise
distinct. There is an absolute constant $C$ such that
\[
               \sum_{(r,\ell)\in\mathcal P}\frac1\ell\le C .
\]
The second coordinates need not be distinct.
\end{lemma}
\begin{proof}
For a sufficiently large power of two $x$, let $N(x)$ count the
pairs with $x<\ell\le2x$. All implied
constants are absolute. At most $x/(\log x)^2$ pairs have
$r\le x/(\log x)^2$. In every other pair both primes are odd and
$\ell=kr+1$ for some even $k\le y=2(\log x)^2$.

Fix such a $k$ and set
\[
 z=\exp((\log x)^{3/4}),\qquad Y_k=\lfloor2x/k\rfloor .
\]
Since $z<x/(\log x)^2$, both $r$ and $kr+1$ exceed $z$. It suffices
to bound the number $S_k$ of integers $1\le b\le Y_k$ for which
$b(kb+1)$ has no prime divisor $s\le z$. The number $\nu_s$ of
forbidden residues modulo $s$ is one if $s\mid k$ and two otherwise.
In particular $\nu_2=1$.
For any set $J$ of these primes, the Chinese remainder theorem
shows that the number of integers $b$ in a forbidden class at
every $s\in J$ differs from $Y_k\prod_{s\in J}(\nu_s/s)$ by at
most $\prod_{s\in J}\nu_s$.

Let $h$ be the smallest even integer satisfying $h\ge(\log x)^{1/8}$.
Truncating inclusion-exclusion at $h$ gives weight one to each
survivor and weight
$\sum_{j=0}^h(-1)^j\binom uj=\binom{u-1}{h}\ge0$
to each integer excluded by $u>0$ primes.
The total rounding error is at most
$\sum_{j=0}^h(2z)^j\le\exp(O((\log x)^{7/8}))$.
With $A=\sum_{s\le z}\nu_s/s$, where $s$ runs over primes, we obtain
\begin{equation}\label{eq:sift}
 S_k\le Y_k\left(\prod_{s\le z}(1-\nu_s/s)+
                  \sum_{j>h}\frac{A^j}{j!}\right)
   +\exp\big(O((\log x)^{7/8})\big).
\end{equation}
Indeed, the omitted elementary symmetric sum in degree $j$
is at most $A^j/j!$.

To bound the tail uniformly in $k$, put $\delta=1/\log z$.
The Euler product gives
\[
 \sum_{s\le z}\frac1s\le \exp(1)\sum_{s\le z}s^{-1-\delta}
 \le \exp(1)\log\!\left(\sum_{n\ge1} n^{-1-\delta}\right)
 \le \exp(1)\log(1+1/\delta).
\]
Thus $A\ll1+\log\log x$. Beyond $h$ the ratio of consecutive
terms is at most $1/2$ for all sufficiently large $x$. Using
$j!\ge(j/\exp(1))^j$ we obtain
\[
       \sum_{j>h}\frac{A^j}{j!}
       \le 2\left(\frac{\exp(1)A}{h+1}\right)^{h+1}
       \le(\log x)^{-3},
\]
since $h\log(h/(1+\log\log x))$ grows faster than $\log\log x$.

At $s\nmid k$ use $1-2/s\le(1-1/s)^2$. The correction factor at
$s\mid k$ is $(1-1/s)^{-1}$, so
\[
 \prod_{s\le z}(1-\nu_s/s)
 \le \frac{k}{\ph(k)}\prod_{s\le z}(1-1/s)^2
 \le \frac{1+\log_2 k}{(\log z)^2}.
\]
Indeed, if $k$ has $j$ distinct prime factors, the $i$th is at
least $i+1$, so $k/\ph(k)\le\prod_{i=1}^j(i+1)/i=j+1\le1+\log_2 k$.
Also $\prod_{s\le z}(1-1/s)^{-1}\ge\sum_{n\le z}1/n\ge\log z$.

Summing over even $2\le k\le y$ gives
\[
 \sum_k Y_k(\log x)^{-3}\ll \frac{x(1+\log y)}{(\log x)^3},
 \qquad
 \sum_k Y_k\frac{1+\log_2 k}{(\log z)^2}
 \ll\frac{x(1+\log y)^2}{(\log x)^{3/2}} .
\]
The sum of the rounding errors is at most
$y\exp(O((\log x)^{7/8}))\ll x/(\log x)^2$.
Adding the pairs with $r\le x/(\log x)^2$ gives
\[
 \frac{N(x)}x\ll \frac1{(\log x)^2}
           +\frac{(1+\log\log x)^2}{(\log x)^{3/2}} .
\]
This bounds the contribution of the interval to the reciprocal
sum and is summable over $x=2^i$. The finitely many smaller
intervals contribute a bounded amount since $r<\ell$ and the
first coordinates are distinct.
\end{proof}

\begin{proof}[Proof of the proportion assertion in Theorem~\ref{thm:density}]
For $v\mid R$, the chain $w_v\mid t_v\mid t_R=w_R$ shows that
$w_v=w_R$ exactly when $v\in\E(R)$ and $t_v=t_R$. Now use
$\E(R)=\E(m)$, \eqref{eq:storage} and $\sum_{v\mid R}\ph(v)=R$
for the equality and upper bounds in~\eqref{eq:density}.

Write $u=r_R=\lcm_{\ell\mid R}\ord_\ell(q)$, with $\ell$ prime.
For every prime $r\mid u$ choose one prime $\ell(r)\mid R$ with
$r^{v_r(u)}\mid\ord_{\ell(r)}(q)$. In particular $r\mid\ell(r)-1$.
Let $S$ be the set of selected primes, with repetitions removed.
Applying Lemma~\ref{lem:sieve} to the pairs $(r,\ell(r))$ gives
$\sum_{\ell\in S}1/\ell\le C$. Deleting repeated second coordinates only decreases the sum.
For $u=1$ take $S=\varnothing$. The choice is used solely in the
proof and requires no factorization of $u$ in the algorithm.

Let $\zeta$ have order $R$ and choose $b$ uniformly modulo $R$.
The order of $\zeta^b$ is $v=R/\gcd(b,R)$. For $\ell^A\parallel R$,
the event $\ell\mid v$ has probability $1-\ell^{-A}$. These events
are independent by the Chinese remainder theorem.
Using $\log(1-z)\ge-2z$ for $0\le z\le1/2$, we obtain
\[
 \Pr(\ell\mid v\text{ for all }\ell\in S)
 \ge\prod_{\ell\in S}(1-1/\ell)\ge \exp(-2C).
\]
On this event, $r_v$ is divisible by every prime power dividing $u$.
Since $r_v\mid u$, we get $r_v=u$. If $w_R=u$, then
$r_v\mid w_v\mid w_R$ gives $w_v=w_R$. If $w_R=2u$, we also
require $8\mid v$. With $A=v_2(R)\ge3$
this means $2^{A-2}\nmid b$ and has probability
$1-2^{2-A}\ge1/2$. Each $\ell(r)$ is odd, so this condition is
independent of the previous ones. Now $q^{r_v}\equiv3\bmod4$ and
$w_v=2u$. Since exactly $\ph(v)$ roots have order $v$, we may take
$c_0=\exp(-2C)/2$, also for $R=1$.
\end{proof}

\section{Arithmetic and total cost}\label{sec:cost}
Each addition, subtraction, multiplication or inversion in $\F_q$
costs one operation. Equality tests and array accesses have unit cost. The unprojected method assumes
that the elements of $\F_q$ can be enumerated in $O(q)$ steps.

\subsection{Integer preprocessing}
We are given $p,a,q=p^a$ and the field representation.
With $L,L_n$ as in Theorem~\ref{thm:main}, we count arithmetic,
division with remainder, comparisons and memory accesses on
$O(L_n+\log(2q))$-bit words separately from field operations.
We use repeated squaring for modular powers and assume no prior
factorization of $n$ or table of orders.

\begin{proposition}\label{prop:pre}
The integers $m,R$, the triples $(e,t_e,H_e)$ for $e\in\E(m)$
and the counts $B,\Ctot,N$ can be computed deterministically
in $O(BL_n^3)$ word operations. Using schoolbook arithmetic
for each word operation gives $O(BL_n^3(L_n+\log(2q))^2)$ bit
operations in this random-access model.
\end{proposition}
\begin{proof}
Remove the $p$-part of $n$ by repeated division. Every squarefree
divisor of $m$ is a core order, so~\eqref{eq:storage} gives
\[
               \rad(m)=\sum_{e\mid\rad(m)}\ph(e)\le B.
\]
Trial division on $m$ takes $O(\rad(m)+L_n)$ divisions. Indeed,
strip every power of each prime found and stop when the square
of the next candidate exceeds the remaining integer. For $m>1$
no trial divisor exceeds the largest prime factor of $m$. For $m=1$
the prime set is empty.

Write $m=\prod_{\ell\in P}\ell^{A_\ell}$. Compute $t_\ell$ by
successive multiplication modulo $\ell$ in at most $\ell-1$
steps, hence at most $|P|\rad(m)$ steps overall. For every
$S\subseteq P$ put $r=\lcm_{\ell\in S}t_\ell$, with empty lcm one.
For the exponents $u$ below use the truncated valuations
\[
 B_\ell(u)=\min\{A_\ell,v_\ell(q^u-1)\},\qquad \ell\in S .
\]
For $u=r$ enumerate all $e=\prod_{\ell\in S}\ell^{j_\ell}$ with
$1\le j_\ell\le B_\ell(u)$ and record $t_e=u$. If $2\in S$,
$A_2\ge3$ and $q^r\equiv3\bmod4$, repeat with $u=2r$ and replace
the range at $2$ by $3\le j_2\le B_2(u)$.

Indeed, $e\in\E(m)$ exactly when $e\mid q^{w_e}-1$, since
$w_e\mid t_e$. For any $e$ of support $S$, formula~\eqref{eq:w}
gives $w_e=r$ unless $8\mid e$ and $q^r\equiv3\bmod4$.
In that case $w_e=2r$ and one must test $e\mid q^{2r}-1$.
When $q^r\equiv3\bmod4$ and $2\in S$, we have $B_2(r)=1$.
An exponent $j_2=2$ then fails the first test and does not
trigger doubling. This proves that the two ranges are disjoint
and exhaustive. To obtain $R$, evaluate~\eqref{eq:w} at $m$ by
modular powering and a gcd.

There are $2^{|P|}\le\rad(m)$ supports. For each support, test
$q^u\equiv1\bmod\ell^j$ for $1\le j\le A_\ell$. Since
$\sum_\ell A_\ell\le L_n$ and $u\le2m$, the lcm and modular
powers cost $O(L_n^2)$ word operations per support. The
truncation loses no information for $H_e$. If $j_\ell=A_\ell$
the extra exponent is zero, and otherwise saturation is equivalent
to $j_\ell=B_\ell(u)$. At $2$ also impose $c_2\le1$ if
$q^{t_e}\equiv3\bmod4$.

We enumerate at most $B$ orders, each requiring
$O(L_n^2)$ further steps to form the products for $e,\ph(e),H_e$,
$\tau(H_e)$ and $\sigma(H_e)$. Now sum~\eqref{eq:counts} and
\eqref{eq:storage}. Every positive summand is at most $m$ and
intermediate products fit in $O(L_n+\log(2q))$ bits. These costs
lie within the asserted bound.
\end{proof}

\subsection{Lifting the labels}
Here $R=e_m$. We use $J(i)$ below as mathematical notation
for a minimal polynomial. The algorithm needs only the entries
at the sampled representatives.

Choose any $P_*\in\I_R$. Proposition~\ref{prop:layer} at $d=m$
gives $P_*(Y^{m/R})\in\I_m$. Set
\[
       \alpha=Y\bmod P_*(Y^{m/R}),\qquad
       \beta=\alpha^{m/R}.
\]
Then $\alpha$ has order $m$ and $\beta$ has minimal polynomial
$P_*$. A reference to $P_*$ and the exponent $m/R$ specify this
quotient field and its distinguished root. Computing the labels
requires no arithmetic in the quotient.

\begin{proposition}\label{thm:labels}
Write $J(i)=\Min_{\F_q}(\beta^i)$ for $0\le i<R$.
For $0\le i<m$ put
\[
 g=\gcd(i,m),\quad d=m/g,\quad u=i/g,\quad e=e_d,\quad h=d/e .
\]
Then
\begin{equation}\label{eq:query}
 \Min_{\F_q}(\alpha^i)=G(X^h),\qquad
 G=J\big((R/e)[u]_e\big).
\end{equation}
For $G\in\I_e$ with $e\in\E(m)$, let $b_G$ be the least
$0\le u<e$ with $J((R/e)u)=G$. For each $h\mid H_e$ the coset
of $G(X^h)$ modulo $m$ has least representative and size given,
respectively, by
\begin{equation}\label{eq:leader}
              \frac{m}{eh}\,b_G\qquad\text{and}\qquad h t_e .
\end{equation}
\end{proposition}
\begin{proof}
The element $\alpha^i$ has order $d$. Since $h=d/e$, we have
\[
       (\alpha^i)^h=\alpha^{(m/e)u}=\beta^{(R/e)u}.
\]
Proposition~\ref{prop:layer} now gives~\eqref{eq:query}.

For $e=1$ we have only $h=1$ and the orbit $\{0\}$.
Suppose $e>1$ and fix $h\mid H_e$. Reduction of units modulo $eh$ to units
modulo $e$ has fibers of size $h$ since $\rad(h)\mid e$.
The inverse image of the orbit of $b_G$ has $ht_e$ elements.
It is a single orbit, since $t_{eh}=ht_e$. Its least representative
is $b_G$ itself, which is a unit modulo $eh$ and is no larger
than any nonnegative lift of a member of its orbit modulo $e$.
By~\eqref{eq:query}, multiplication by $m/(eh)$ carries this
orbit onto the one corresponding to $G(X^h)$ modulo $m$.
It preserves the ordering of representatives in $[0,eh)$,
which proves~\eqref{eq:leader}.
\end{proof}

\begin{example}\label{ex:four}
Over $\F_4=\F_2[y]/(y^2+y+1)$ let $n=90$, so $m=45$.
Here $R=B=15$, $\Ctot=25$ and $N=15$. Take $P_*=X^2+X+y$.
For a root $\beta$ we have $\beta^2=\beta+y$, $\beta^4=\beta+1$
and $\beta^5=y$. Hence $\beta\notin\F_4$ and its order divides
$15$ but divides neither $3$ nor $5$. For $i=8$ we get $d=45$,
$e=15$ and $h=3$. Since $\beta^8=\beta+y+1$ satisfies
$(\beta^8)^2+\beta^8=y+1$, we have $J(8)=X^2+X+y+1$.
The factor is $X^6+X^3+y+1$, with multiplicity two. Its coset
in cyclic order is $(2,8,32,38,17,23)$ and its least element is $2$.
\end{example}

\subsection{Algorithm 1 (adaptive factorization with shared coefficients)}
\refstepcounter{method}\label{alg:adaptive}
The input consists of $n$ and the fixed field $\F_q$.
\begin{enumerate}
\item Compute $m$, the multiplicity $p^\nu$, $R=e_m$, and the triples
$(e,t_e,H_e)$ in Proposition~\ref{prop:pre}. Put $t=t_R$ and
$k=\ph(R)/t$.
\item If $k=1$ take $P=\Phi_R$. Otherwise apply the bounded tests
of Section~\ref{sec:budget}. If needed continue with
Theorem~\ref{thm:half} on the current divisor of $\Phi_R$.
Stop at degree $t$ and call the resulting polynomial $P$.
\item For $\mathcal V=\E(m)$ use
Proposition~\ref{prop:batch} with $P$. Retain the polynomial
and the least representative for each core. The entry at
$(e,b)=(R,1)$ for $R>1$ is already known. If the negative of
an orbit is a different orbit, its polynomial is
$X^{t_e}G(1/X)/G(0)$. Thus one may skip that recurrence computation
and form the period only on the first request.
\item Choose $P_*\in\I_R$ by a fixed rule and change the labels
as described below. Return the multiplicity, the records grouped
by $(e,H_e)$, a reference to $P_*$ and the exponent $m/R$.
\end{enumerate}

For $R>1$ let $\beta_0$ be a root of $P$ and let $c$ be the
label of $P_*$ relative to $\beta_0$. Then $c$ is a unit modulo
$R$ and $\beta_0^c$ is a root of $P_*$. With this new reference
root the label $b$ at order $e>1$ becomes
\begin{equation}\label{eq:change}
           \min_{0\le j<t_e}[c^{-1}bq^j]_e .
\end{equation}
Indeed, $e\mid R$, and a new exponent $v$ represents the same
factor precisely when $(\beta_0^c)^{(R/e)v}$ is conjugate to
$\beta_0^{(R/e)b}$, or $cv\equiv bq^j\pmod e$ for some $j$.
Any other root of $P_*$ gives the same minimum. The two reference
roots themselves need not be conjugate. For example, at $q=2$,
$R=7$, the orbits of $1$ and $3$ are $\{1,2,4\}$ and $\{3,6,5\}$.
The label at $e=1$ is always zero.

The default rule takes the lexicographically least coefficient
vector of a member of $\I_R$, starting at the constant term.
For $R=1$ use $P_*=X-1$.

\begin{proof}[Proof of Theorem~\ref{thm:main}]
Steps 1 and 2 require only integer parameters and polynomial
arithmetic over the ground field. In particular, $t$ is known
from the order computation. The existence of a root of $P$ is
used for the interpretation of the sequence only after $P$ has
been constructed. By the first part of the proof of
Theorem~\ref{thm:density}, $\E(m)=\E(R)$
and $R$ belongs to this set. Thus step 3 includes $\I_R$ and
gives exactly the cores in Proposition~\ref{prop:storage}.
The label assertion follows from~\eqref{eq:change} and
Proposition~\ref{thm:labels}.

Propositions~\ref{prop:seed} and~\ref{prop:batch} give the more
precise field operation bound
\begin{equation}\label{eq:total}
 O_q\big(\cost(R)\Lambda\log(2k)+\cost(B)\log(2t)\big).
\end{equation}
Selecting $P_*$ by a scan takes $O(\ph(R))$ coefficient comparisons.
The reciprocal operations cost $O(B)$, and the label changes visit
at most $B$ orbit entries. If a small candidate passes
\eqref{eq:certify}, or $k=1$, one may replace the first summand in
\eqref{eq:total} by $\cost(R)$. The general bound follows since
$B\le R\le B/c_0$ by Theorem~\ref{thm:density}, and
$\log(2k),\Lambda,\log(2t)$ are $O(L)$.

Integer preprocessing is covered by Proposition~\ref{prop:pre}.
The subsequent scans and index shifts take $O(R\Lambda^2)$ word
operations by the argument in Theorem~\ref{thm:dense}, including
gcd tests for the units. Inverses in~\eqref{eq:change} are found
once per order. An array indexed by order and another indexed
by the representative within each order suffice for grouping.
The storage for these indices is bounded by
$O(\sum_{e\mid R}e)=O(R\Lambda)$. By Theorem~\ref{thm:density}
and $R\mid m$, $R\Lambda^2=O(BL_n^2)$, within the additional
word bound of the theorem.
Enumerating $h\mid H_e$ and writing out each dense $G(X^h)$
are optional additional output operations.
\end{proof}

\subsection{A prescribed root}
If the labels must refer to a prescribed primitive $m$th root
$\xi$, it suffices to supply $P_*=\Min_{\F_q}(\xi^{m/R})$, since
$\alpha\mapsto\xi$ then defines an embedding. Here primitivity
of $\xi$ and the relation between the supplied data and $\xi$
are promises. A test for membership in $\I_R$ alone cannot check
compatibility with an independently specified embedding.
Given this $P_*$,
use it directly in step~3, with no relabelling. One may verify a
monic polynomial of degree $t_R$ by division into $\Phi_R$ in
$O(\cost(R))$ operations including construction of $\Phi_R$,
or use~\eqref{eq:certify} in $O(\cost(t_R)\Lambda^2)$ operations.
The latter bound includes the modular powers and the gcds.
If the input is
$\Min_{\F_q}(\xi)$, extract the coefficients at indices divisible by
$m/R$ to recover $P_*$. The cost then includes reading the input.

If $\xi$ is given in coordinates in an extension of degree $D$,
let $U_D$ bound the cost in base field operations of addition,
multiplication and conversion of base field scalars in both
directions in that representation. Compute $\xi^{m/R}$ by binary powering and
generate its $t_R$ conjugates by successive $q$th powers.
A balanced product tree multiplies the corresponding linear factors
in $O(\cost(t_R)\log(2t_R))$ extension field operations.
The product is $P_*\in\F_q[X]$. The additional cost in base field
operations is
\begin{equation}\label{eq:external}
 O\big(U_D(\log(2m)+t_R\log(2q)+\cost(t_R)\log(2t_R))\big).
\end{equation}
With a supplied power basis and defining polynomial we may take
$U_D=O(\cost(D))$.

For an individual root of $G(X^h)$, form $\F_q[Z]/(G)$ and
adjoin a root of \mbox{$T^h-\overline Z$}. This binomial is irreducible
over $\F_q[Z]/(G)$ by the degree calculation in
Proposition~\ref{prop:layer}. The stored coefficients and $h$
specify this tower.

\subsection{A variant for varying base fields}\label{sec:varying}
The order-$R$ problem allows us to reduce the number of scalar
tests from $q$ to $p$. The argument needs a stabilizer calculation
only at $R$. Section~\ref{sec:scalar} considers simultaneous
separation at all divisors of $R$.

\begin{corollary}\label{cor:vary}
Given a power basis of $\F_q$ over $\F_p$, a variant of Algorithm~\ref{alg:adaptive}
uses
\begin{equation}\label{eq:vary}
 O\big(B(L^3+pL^2)\log(2L)+\cost(a)\log^2(2a)+a\log(2p)\big)
\end{equation}
operations in $\F_q$, with integer processing separate.
\end{corollary}
\begin{proof}
The case $R=1$ is immediate. For $R>1$ use $P_*=P$, with
all choices in the search deterministic, and order the prime
field by $0,1,\ldots,p-1$. Thus no lexicographic comparison of
extension field elements is required. Write $b=\ord_R(p)$ and $\rho=\gcd(a,b)$, so that
$t=b/\rho$. Take $\gamma$ nonzero of degree $\rho$ over $\F_p$
in $K=\F_{p^\rho}\subseteq\F_q$. Proposition~\ref{prop:universal}
in Appendix~\ref{sec:coeff} constructs such a coefficient in the
last two terms of~\eqref{eq:vary}, independently of any polynomial
factorization. For $x\in\mu_R$, $T(x)\in\F_q\cap\F_{p^b}=K$.
Replace $T$ in the witness search by
\[
    V=\sum_{i=0}^{\rho-1}\gamma^{p^i}\tau_{p^i}T .
\]
This evaluates to $\Tr_{K/\F_p}(\gamma T(x))$ on $\mu_R$.
The cosets $p^iH$ for $0\le i<\rho$ partition $\langle p\rangle$
in $U$, with distinct nonzero coefficients on distinct cosets.
Thus $\tau_\delta V=V$ in $\mathcal A$ precisely for $\delta\in H$.
The support forces $\delta\in\langle p\rangle$, and a shift of
its cosets preserving their coefficients fixes each coset.
When $\delta$ is a unit outside $H$, the nonzero difference
$V-\tau_\delta V$ on $\mu_R$ thus has a nonzero value at some
power of every primitive root. One can fill the $b$ positions
from the list of conjugates in
$O(R+\rho\log(2p))$ field operations.

Skip the preliminary tests. Each $p^iH$ is stable under
multiplication by $q$, so $\tau_qV=V$. The difference of two
translates takes values in $\F_p$, even though its coefficients
need not lie there. Lemma~\ref{lem:witness} now uses the
exponent $p-1$, and~\eqref{eq:fibregcd} ranges over $\F_p$.
In~\eqref{eq:round} replace $q$ by $p$. The degrees $d$ at the
beginnings of successive rounds decrease at least geometrically,
so $\sum_d\cost(d)\log(2d)=O(\cost(R)\Lambda)$.
All other terms together cost
$O(\cost(R)(\Lambda+\log(2p))\log(2k))$.
Since $\log(2k)\le\Lambda$ and $\rho\le R$, adding the recovery
cost and applying Theorem~\ref{thm:density} gives~\eqref{eq:vary}.
Only the separation tests change. The sequence in
Section~\ref{sec:period} remains over $\F_q$.
\end{proof}

If only $p,a$ are given, construct the field required
in~\eqref{eq:vary} by testing monic polynomials $P$ of degree $a$
over $\F_p$ in order. Compute successive $p$th powers of $Y$
modulo $P$. Reject $P$ if $\gcd(P,Y^{p^i}-Y)\ne1$ for some
$1\le i\le\lfloor a/2\rfloor$. A reducible $P$ has an irreducible
factor of such a degree $i$, hence a factor of $Y^{p^i}-Y$.
An irreducible $P$ passes every test. Trying at most $q$ candidates costs
$O(qa\cost(a)(\log(2p)+\log(2a)))$ operations in $\F_p$.

\subsection{Shared factorization over Galois rings}\label{sec:shared-gr}
A single lifted array can serve all the substitutions of a core,
even when $p\mid n$. The local block decomposition and the
coefficient twist are described in~\cite[Section~3.5]{ZW}.
Here we use the deterministic field algorithm to supply the cores
and arrange the lifts so that the original labels remain valid.

Fix $q=p^a$. Let $A_s=\operatorname{GR}(p^s,a)$, $s\ge1$, be given
as $(\Z/p^s\Z)[Z]/(\Pi)$, where $\Pi$ is monic of degree $a$
and its reduction defines the specified $\F_q$. For $1\le i\le s$
use $A_i=A_s/p^i A_s$, and write a bar for reduction modulo $p$.
As before, $n=p^\nu m$ with $p\nmid m$. Write $G^{[\nu]}$ for the
polynomial obtained by raising each coefficient of $G$ to the
power $p^\nu$ in $\F_q$. For $e\in\E(m)$ and $G\in\I_e$, let
$K_G$ be the unique monic divisor of $Y^e-1$ over $A_s$ reducing
to $G^{[\nu]}$. It exists by coprime Hensel lifting since $p\nmid e$.

\begin{corollary}[Shared lifts]\label{cor:shared-gr}
Up to reordering, the unique factorization of $X^n-1$ over $A_s$
into pairwise comaximal monic blocks of positive degree with local
quotients is
\begin{equation}\label{eq:shared-gr}
 X^n-1=\prod_{e\in\E(m)}\prod_{G\in\I_e}\prod_{h\mid H_e}D_{G,h}(X),
 \qquad D_{G,h}(X)=K_G(X^{p^\nu h}).
\end{equation}
The block $D_{G,h}$ reduces to $G(X^h)^{p^\nu}$, has residue
label $mb_G/(eh)$ and has largest substitution exponent $p^\nu h$.
For $\nu=0$ the blocks are basic irreducible, that is, irreducible
after reduction. The minimum numbers of nonleading coefficient
slots in the shared and separate array models of
Proposition~\ref{prop:storage} are $B$ and $\Ctot$, respectively.

In addition to the costs of Theorem~\ref{thm:main}, lifting and
storing the shared coefficient arrays deterministically takes
$\widetilde O(Bs\log q)$ bit operations. The divisors of $H_e$
need not be enumerated.
\end{corollary}

\begin{proof}
For $h\mid H_e$ we have $eh\mid m$ by Lemma~\ref{lem:fiber}.
Hence $K_G(X^h)$ divides $X^{eh}-1$ and thus $X^m-1$.
The coefficient automorphism permutes each $\I_e$, so the
reductions of these divisors are precisely the distinct
irreducible factors of $X^m-1$. The divisors are pairwise comaximal
over $A_s$ since a lifted B\'ezout relation has right
side $1+pU(X)$, a unit. Their product divides $X^m-1$ and has
the same degree and leading coefficient. Substitution of
$X^{p^\nu}$ gives~\eqref{eq:shared-gr}. In the residue field,
\[
 \overline{D}_{G,h}(X)=G^{[\nu]}(X^{p^\nu h})=G(X^h)^{p^\nu}.
\]
The label is that of the unique irreducible factor of this
reduction, relative to the same $\alpha$ as in~\eqref{eq:leader}.
The twist is applied only in $\F_q$. Without it the residue factor
would be $G^{[-\nu]}(X^h)$, with the inverse coefficient twist.
The displayed reductions are pairwise coprime primary polynomials,
so the same B\'ezout argument applies to the blocks. As $(p)$ is nilpotent,
each quotient is local exactly when its reduction is local.
In any such decomposition, locality permits only one irreducible
residue factor per block, and comaximality assigns its entire
multiplicity to that block. Uniqueness now follows by coprime
Hensel lifting of the primary factors. A local block can itself
be reducible, as $X^2-1=(X-1)(X+1)$ over $\Z/4\Z$ illustrates.

Reduction can only delete support positions. Since $\overline K_G$
has the support of $G$ and $h(G)=1$, the positive support indices
of $K_G$ also have gcd one.
Thus the maximal exponent for $D_{G,h}$ is $p^\nu h$. If
$D_{G,h}=U(X^j)$, then $j\mid p^\nu h$ and $U=K_G(X^{p^\nu h/j})$.
Such an array has at least $\deg G$ slots and determines $K_G$
by maximal deflation. Distinct $G$ require distinct arrays since
their lifts have distinct reductions. Summing once per core or
once per block proves both minima by~\eqref{eq:storage}.

Track $\nu\bmod a$ while removing the $p$-part of $n$. Retain
$p^\nu$ once, $(e,H_e)$ once per order and $(b_G,K_G)$ once per
core. Keep the reference to the record for $P_*$, which is
recovered by applying the inverse twist to its reduction.
The coefficient twists cost $O_q(B)$ field operations.

Here the lifting polynomial is $Y^e-1$, even when $p\mid n$.
Let $P\in A_{u+v}[Y]$ be any monic lift of the current degree-$d$
factor at precision $u$, where $d=\deg G$, $1\le v\le u$ and
$u+v\le s$. Monic division gives $Y^e-1=PQ+p^u E$ with
$\deg E<d$. The remainder determines $E\in A_v[Y]$ uniquely
by the coordinatewise bijection $A_v\to p^uA_{u+v}$,
$c\mapsto p^u c$. Modulo $(P,p^v)$ we have $Y^e=1$ and, by
differentiation before reduction, $YP'Q=e$. Thus $Q$ is a unit
there since $p\nmid e$. Set
\[
   \Delta=\operatorname{rem}_{P\bmod p^v}(Ee^{-1}YP')\in A_v[Y],
   \qquad P_{\rm new}=P+p^u\Delta .
\]
In particular $\deg\Delta<d$, so $P_{\rm new}$ is monic of degree
$d$. Write $E-\Delta Q=PW\bmod p^v$. Then
$(P+p^u\Delta)(Q+p^uW)=Y^e-1\bmod p^{u+v}$ since $2u\ge u+v$.
Uniqueness makes the result independent of the temporary lift.
See~\cite[Theorem~3.8]{ZW} and, for the inverse over the prime
field,~\cite[Remark~2]{WDYH}.

Compute the remainder by binary powering without forming $Q$.
Since $e\mid R=O(B)$ by Theorem~\ref{thm:density}, each step uses
$O(\log(2B))$ modular products. At target precision $w=u+v$ the
cost per product is $\widetilde O(dw\log q)$ bit operations by
\cite[Lemma~A.1]{ZW}. Differentiation and exact coordinate division
fit this bound. Compute $e^{-1}$ once per order to precision $s$
by Newton iteration from its inverse modulo $p$. With
$w=\min(2u,s)$ the target precisions sum to $O(s)$ per core.
There are at most $B$ orders and $\sum_G\deg G=B$. This gives
the lifting term of~\cite[Theorem~A.2]{ZW}, including the scalar
inverses and writing the $B$ coefficients. For $s=1$ only the
twist and storage are needed. The soft bound hides logarithmic
factors in $B$ and the ring parameters. It excludes the integer
work of Theorem~\ref{thm:main} and any expansion of the blocks.
\end{proof}

\begin{example}\label{ex:shared-gr}
Continue Example~\ref{ex:four} with $A_2=(\Z/4\Z)[u]/(u^2+u+1)$
and $\bar u=y$. For $n=90$, $G=Y^2+Y+y+1$ and $h=3$ we have
$G^{[1]}=Y^2+Y+y=P_*$. In this case
\[
  K_G=Y^2+(1+2u)Y+u,\qquad D_{G,3}=X^{12}+(1+2u)X^6+u .
\]
Indeed, modulo $K_G$ one has $Y^4=3Y+3+2u$ and $Y^5=u$,
so $Y^{15}=1$. The reduction is
$X^{12}+X^6+y=(X^6+X^3+y+1)^2$, retaining label $2$.
Lifting $G$ without the twist gives residue factor $X^6+X^3+y$.
Its roots are the inverse Frobenius images of the original roots,
so its coset is $2^{-1}C_2=C_1$ modulo $45$, with label $1$.
For $e=1,3,5,15$ the values of $H_e$ are $1,3,1,3$,
respectively. Thus the $15$ blocks occupy $15$ shared slots,
$25$ separate core slots or $90$ slots when expanded.
\end{example}

\section{Comparison with external implementations}\label{sec:checks}

We ask how the cost of producing the full list compares with two
library routines, and how much the choice of a first factor matters
when labels are required. We also isolate the inputs on which the
deterministic halving step is reached. Our implementation uses
Algorithm~\ref{alg:adaptive}, with $R=e_m$ and the bounded tests of
Section~\ref{sec:budget}. To produce dense output we expand its
records, so the time includes the work spent computing labels.

\subsection{Outputs and methods}
For the dense comparison each program starts with $n$ and the
ground field and returns the same sorted list of coefficient tuples
and multiplicities. The following methods have different access
to the structure of the input.
\begin{itemize}
\item \emph{FLINT} builds $X^n-1$ and calls the general polynomial
factorization routine through \texttt{python-flint}~\cite{Flint}.
\item \emph{PARI} uses $p\nmid n$ and $q=p$. Inside PARI/GP it
enumerates all $d\mid n$ and concatenates the lists returned by
\texttt{factormodcyclo}$(d,p)$~\cite{PARI}. This exploits the
cyclotomic layers directly.
\item \emph{Random} changes only the first-factor search in
Algorithm~\ref{alg:adaptive}. It samples independent uniform coefficients on the
monomial orbits modulo $R$ and retains a smallest nonempty proper
scalar fiber, repeating as needed. The distribution is justified
in Section~\ref{sec:random}.
\end{itemize}
We check all coefficients and multiplicities after each trial.
FLINT and PARI need not assign labels. Random and Algorithm~\ref{alg:adaptive} also
agree on their complete shared records.

For the \emph{shared} comparison, the \emph{Hybrid} method calls
\texttt{factormodcyclo}$(R,p,1)$ for a single primitive factor.
After converting its coefficients it uses exactly the recovery,
normalization and labelling code of Algorithm~\ref{alg:adaptive}. Both programs stop
before dense expansion. We compare the complete records, including
the labels relative to the same $P_*$. The hybrid thus measures the
effect of replacing the first-factor routine within a common program,
including the cost of the interface.

\subsection{Inputs and measurement}
Blocks I and II each contain every $n$ prime to $p$ in two intervals.
For $q=2$ the intervals are $[513,1023]$ and $[1025,1535]$,
respectively. For $q=3$ they are $[385,576]$ and $[577,768]$.
Each block has $256$ binary and $128$ ternary inputs. For a further
comparison with PARI, block III samples $32$ distinct admissible
lengths without replacement in each of the six cells
\[
   q\in\{2,3\},\qquad 2^b\le n<2^{b+1},\quad b\in\{11,12,13\}.
\]
We fixed the sample before timing, using seed $20261229$.
The three blocks are disjoint.

We used one thread on a shared AMD EPYC 9V74, with Python 3.12.16,
\texttt{python-flint} 0.9.0 (FLINT 3.6.0) and \texttt{cypari}
2.5.7 (PARI 2.15.4). The FLINT and Random comparisons form one
batch. The PARI and Hybrid comparisons form another. Each batch
runs three programs in all six orders per input, shuffling the
input list on each pass. In the second batch we record the time of
Algorithm~\ref{alg:adaptive} both before and after expansion. Timings include
integer processing, input polynomial construction where needed,
and conversion to the common output. Imports, field setup, GP
function definitions, random seed initialization, checking and
writing the results are excluded.

For each input $x$ and method $J$ let $T_J(x)$ be its median
wall time over the six runs. With $A$ denoting Algorithm~\ref{alg:adaptive} at the
corresponding output stage, put
\[
                 r_J(x)=T_J(x)/T_A(x).
\]
We form ratios only within a batch. A win for $A$ means $r_J(x)>1$.
We also count $r_J(x)>1.10$ to distinguish small differences.
Medians of ratios give each input equal weight.

\begin{table}[tbp]
\caption{Comparison by output. Counts refer to the number of
inputs with the indicated ratio of comparison time to adaptive
time. A median above one favors Algorithm~\ref{alg:adaptive}.}
\label{tab:external}
\centering\small
\setlength{\tabcolsep}{3pt}
\begin{tabular*}{\linewidth}{@{\extracolsep{\fill}}cllrrr@{}}
\toprule
Block & Output & $J$ & $r_J>1$ & $r_J>1.10$ & Median $r_J$\\
\midrule
I & Dense & FLINT & 384/384 & 384 & 23.427\\
II & Dense & FLINT & 384/384 & 384 & 44.457\\
I & Dense & Random & 308/384 & 216 & 1.120\\
II & Dense & Random & 276/384 & 204 & 1.113\\
\midrule
I & Dense & PARI & 132/384 & 115 & 0.767\\
II & Dense & PARI & 109/384 & 91 & 0.681\\
III & Dense & PARI & 49/192 & 47 & 0.379\\
\midrule
I & Shared & Hybrid & 285/384 & 218 & 1.165\\
II & Shared & Hybrid & 236/384 & 165 & 1.063\\
III & Shared & Hybrid & 70/192 & 50 & 0.878\\
\bottomrule
\end{tabular*}
\end{table}

\subsection{Results}
Table~\ref{tab:external} separates the general and the specialized
comparisons. Algorithm~\ref{alg:adaptive} is faster than general FLINT factorization
on both complete blocks. The difference from Random is much
smaller. For dense lists PARI is faster on a majority of inputs in
each block. For identical shared output Algorithm~\ref{alg:adaptive} is faster than
Hybrid on a majority of inputs in I and II, but on only $70/192$
in III. A faster first-factor routine on one range of lengths
can therefore lose its advantage on another.

The two comparisons with PARI answer different questions.
The dense routine computes every layer separately. Hybrid makes
a single call for one factor, then shares the recovery work across
all layers. Neither comparison alone measures the cost of computing
the labels, since changing the method also changes the arithmetic
or the choice of the initial factor.

The number $k=\ph(R)/t_R$ counts primitive orbits at the reduced
length. We selected the split at $k=16$ after inspecting block I
and kept it fixed for II and III. It plays no role in Algorithm~\ref{alg:adaptive}.
Table~\ref{tab:strata} reports the dense PARI comparison. The
pooled median for $k\ge16$ favors Algorithm~\ref{alg:adaptive} in all three blocks,
but the pattern weakens on larger inputs. In III the binary
and ternary subsets give opposite rankings. The binary program
also uses packed operations for recurrences of degree at most
$512$. These observations do not isolate a causal effect of $k$.

\begin{table}[tbp]
\caption{Dense comparison with PARI by number of primitive orbits.
Each entry gives wins for Algorithm~\ref{alg:adaptive} and the median ratio. The last
two rows partition the second row.}
\label{tab:strata}
\centering\small
\setlength{\tabcolsep}{2pt}
\begin{tabular*}{\linewidth}{@{\extracolsep{\fill}}lrrrrrr@{}}
\toprule
&\multicolumn{2}{c}{I}&\multicolumn{2}{c}{II}&\multicolumn{2}{c}{III}\\
\cmidrule(lr){2-3}\cmidrule(lr){4-5}\cmidrule(l){6-7}
Subset& Wins & Ratio & Wins & Ratio & Wins & Ratio\\
\midrule
$k<16$ & 94/343 & 0.685 & 69/336 & 0.611 & 23/149 & 0.344\\
$k\ge16$ & 38/41 & 1.681 & 40/48 & 1.466 & 26/43 & 1.400\\
\midrule
$k\ge16$, $q=2$ & 28/29 & 2.089 & 32/36 & 2.133 & 20/27 & 1.990\\
$k\ge16$, $q=3$ & 10/12 & 1.169 & 8/12 & 1.093 & 6/16 & 0.732\\
\bottomrule
\end{tabular*}
\end{table}

For example, in a separate batch over $\F_2$ the dense times of
Algorithm~\ref{alg:adaptive} and PARI at $n=4093$ ($k=1$) were $2.307$ and $0.703$
ms. At $n=4095$ ($k=144$) they were $4.803$ and $13.458$ ms.
Even at $k=16$ the ordering can reverse, as at $n=1955$.
Section~\ref{sec:detail} reports the full set of individual
examples and the effect of excluding output conversion for the
libraries. The timings depend on the interfaces and arithmetic
kernels, particularly for short runs on a shared machine.

\subsection{When the preliminary tests do not suffice}
In blocks I, II and III the numbers of inputs with $k=1$ were
$52$, $48$ and $20$. Candidate certification succeeded on $13$,
$12$ and $3$ further inputs. The orbit sum tests completed every
other search. These blocks therefore give no direct measure of
the cost of the guaranteed halving procedure.

We separately scanned all $R=e_R$ with $p\nmid R$ and
$2\le R\le6000$ for $q=2$, or $2\le R\le3500$ for $q=3$.
Of $2565$ binary and $2002$ ternary lengths, exactly the three
in Table~\ref{tab:stress} reached Theorem~\ref{thm:half}.
Each retained two orbits after the preliminary tests and required
one proper overlap. We compared Random with Algorithm~\ref{alg:adaptive} and
with a third method (Random finish) that changes only the final
halving procedure to random scalar tests. All three return the
same shared output. Random finish took less time than Algorithm~\ref{alg:adaptive} on all three
inputs, even though both methods had done the same work before
the last split. Random was faster still. The deterministic step
gives the worst-case bound in Proposition~\ref{prop:seed}.

\begin{table}[tbp]
\caption{All transitions found in the scan, with $q=2$ and $n=R$.
The column $u$ counts preliminary orbit sum tests. Times are
medians in milliseconds over twelve trials after one warm-up,
using each of the six orders twice.}
\label{tab:stress}
\centering\small
\setlength{\tabcolsep}{3pt}
\begin{tabular*}{\linewidth}{@{\extracolsep{\fill}}rrrrrrr@{}}
\toprule
$R$ & $t$ & $k$ & $u$ & Algorithm 1 & Random & Random finish\\
\midrule
1955 & 88 & 16 & 12 & 5.710 & 2.710 & 3.469\\
2779 & 132 & 18 & 15 & 16.471 & 5.916 & 7.980\\
5785 & 132 & 32 & 15 & 51.408 & 12.213 & 15.964\\
\bottomrule
\end{tabular*}
\end{table}

\subsection{Simultaneous refinement and independent checks}
A separate three-run experiment on block I compared Algorithm~\ref{alg:adaptive}
with simultaneous refinement (Algorithm~\ref{alg:simult} in Section~\ref{sec:trace}) and
Random, all with identical shared output. Algorithm~\ref{alg:adaptive} was faster
on $384/384$ and $301/384$ inputs, respectively, with median ratios
$7.169$ and $1.130$. For the simultaneous method one propagates
a partition of the entire root set through successive power maps.
Its bound in Section~\ref{sec:labels} is $O_q(BL^4\log(2L))$, one logarithmic
factor larger than the bound in Theorem~\ref{thm:main}.

On $1536$ inputs over twelve fields, expanding the shared output
gave the same $12\,713$ factors with multiplicities as general
factorization. We checked halving on $11\,222$ subsets of primitive
orbits, including $1461$ stabilizer cases, and tested recovery at
$15\,750$ steps for $597$ choices of $(q,R,P)$. Section~\ref{sec:tests} gives the ranges, independent tests of the labels and
recurrences, and comparisons with simultaneous refinement and
explicit products of conjugates.

\appendix
\renewcommand{\theHsection}{A.\arabic{section}}
\renewcommand{\theHequation}{\theHsection.\arabic{equation}}
\section{A trace coefficient for varying base fields}\label{sec:coeff}
For Corollary~\ref{cor:vary} we need an element of degree
$\rho$ in the given field. The choice of coefficient below also
works for the simultaneous method of Section~\ref{sec:scalar}. In this appendix
$n$ denotes a divisor of $a$, independently of the input length.
Write
$\Tr_{i/j}$ for the trace from $\F_{p^i}$ to $\F_{p^j}$ when $j\mid i$.

\begin{proposition}\label{prop:universal}
Given a power basis $\F_q=\F_p[\theta]$, one can deterministically
construct $\delta\in\F_q$ such that $z_n=\Tr_{a/n}(\delta)$ is
nonzero of degree $n$ over $\F_p$ for every $n\mid a$. The cost is
\[
 O\big(a\log(2p)+\cost(a)\log^2(2a)\big)
\]
operations in $\F_q$, including the evaluation of $z_n$ for any
one specified $n\mid a$.
\end{proposition}
\begin{proof}
Write $a=p^c s$ with $p\nmid s$ and let $\sigma(x)=x^p$.
For $n\mid a$ put
\[
 Q_n(Z)=\prod_{0\le i<a/n}(Z-\sigma^{in}\theta)\in\F_{p^n}[Z].
\]
For each prime power $n=\ell^i>1$ dividing $s$, the polynomials
$Q_n$ and $\sigma^{n/\ell}Q_n$ have disjoint root sets. Choose the
coefficient $y_n$ of lowest index in $Q_n$ that changes under $\sigma^{n/\ell}$,
and set $x_n=y_n-\sigma^{n/\ell}y_n$. This nonzero element has
trace zero to $\F_{p^{n/\ell}}$. Since $\ell\ne p$, it lies outside
that field and has degree $n$.

Put $u=1+\sum_n x_n$, summing over these prime powers. If $r=1$
or $r$ is one of the prime powers in the sum, then
\[
 \Tr_{s/r}(u)=\frac{s}{r}\left(1+\sum_{n\mid r,\ n>1}x_n\right).
\]
Indeed, for $n\nmid r$ the conjugates of $x_n$ under $\sigma^r$
sum over complete cycles for the extension of degree
$n/\gcd(n,r)$, whose trace factors through $\Tr_{n/(n/\ell)}$.
For $r>1$ only $x_r$ lies outside the maximal proper subfield
of $\F_{p^r}$, so the displayed trace has degree $r$. For $r=1$
it equals $s\ne0$ in $\F_p$.

By Lagrange interpolation at the roots of $Q_s$, the element
$v=\theta^{a/s-1}/Q_s'(\theta)$ has $\Tr_{a/s}(v)=1$. This follows
by comparing leading coefficients for $Z^{a/s-1}$.
Take $v=1$ if $a=s$. Then $\delta=uv$ has trace $u$ to $\F_{p^s}$.
For any $n\mid a$, $\Tr_{n/1}(z_n)=s\ne0$. If $z_n$ belonged to
$\F_{p^{n/\ell}}$ for a prime $\ell\mid n$, then $\ell=p$ would
contradict this trace. Otherwise put $r=\ell^{v_\ell(n)}$.
Now $z_r=\Tr_{n/r}(z_n)$ would be fixed by $\sigma^{n/\ell}$ and
hence lie in $\F_{p^{r/\ell}}$, since $\gcd(r,n/\ell)=r/\ell$.
This is again a contradiction. This excludes
every maximal proper subfield of $\F_{p^n}$.

Tabulate the conjugates of $\theta$ in $O(a\log(2p))$ operations.
Build both polynomials for each prime power using the corresponding
indices in that table. There are at most $\log_2 a$ prime powers.
Each product tree, including the one for $Q_s$, costs
$O(\cost(a)\log(2a))$. Comparing corresponding coefficients in each pair of products
finds $y_n$ and its conjugate directly, without applying a
Frobenius power to each coefficient. These scans take
$O(a\log(2a))$ operations in total. The remaining evaluations
and sums fit within the stated bound. To obtain the specified trace $z_n$,
tabulate the conjugates of $\delta$ in $O(a\log(2p))$ further
operations and sum the entries at indices divisible by $n$.
\end{proof}

\clearpage
\setcounter{section}{0}
\setcounter{table}{0}
\renewcommand{\thesection}{S\arabic{section}}
\renewcommand{\theHsection}{Suppl.\arabic{section}}
\renewcommand{\thetable}{S\arabic{table}}
\renewcommand{\theHtable}{Suppl.\arabic{table}}
\section*{Supplementary material}
Sections~\ref{sec:trace}--\ref{sec:labels} describe a second deterministic
method that refines all factors simultaneously and returns the
same labelled records as Algorithm~\ref{alg:adaptive}.
Sections~\ref{sec:unit} and~\ref{sec:random} treat two ways to split
a single cyclotomic layer. Sections~\ref{sec:tests} and~\ref{sec:detail}
give verification results and detailed comparisons.

\subsection*{Notation}
Let $q=p^a$, $n=p^\nu m$ with $p\nmid m$, and let
$\I_d$ consist of the irreducible factors of $\Phi_d$ over
$\F_q$ for $p\nmid d$. Write $t_d=\ord_d(q)$, $t_1=1$ and
$[i]_d$ for the least nonnegative residue of $i$ modulo $d$.
Use $e_d$ and $w_d$ from~\eqref{eq:w}. Every member of $\I_d$
has maximal substitution exponent $h_d=d/e_d$.
The core orders form $\E(m)=\{e\mid m:t_e=w_e\}$.
Their total coefficient count is $B=\sum_{e\in\E(m)}\ph(e)$ and
$L=\lceil\log_2(2+B)\rceil$. For an arbitrary working length $R$
prime to $p$, put $\Lambda=\lceil\log_2(2R)\rceil$ and
$\cost(s)=s\log(2s)\log\log(4s)$, with base-two logarithms.
For multiplication, division and gcd costs we use the conventions
of Section~\ref{sec:one}. Field-operation bounds exclude integer
preparation. For example, after the prime divisors of $R$ are
known, the cycles, local orders and stratum indices can be obtained
by scanning residues and modular multiplication, within
$O(R\Lambda^2)$ word operations for fixed $q$.

\section{Separating Frobenius orbits by power maps}\label{sec:trace}
This section describes the simultaneous algorithm used as a
deterministic comparison in Section~\ref{sec:tests}. Its treatment
of traces also provides the setting for the projection classification
in Section~\ref{sec:scalar}. In Sections~\ref{sec:trace} and~\ref{sec:scalar} let $R$ be any
positive integer prime to $p$. The irreducible factors of
$F=X^R-1$ correspond to the $q$-Frobenius orbits on its root set
$\mu_R\subset\overline{\F}_p$. Our partitions of $\mu_R$ have Frobenius-stable
blocks. We work with the corresponding polynomials in $\F_q[X]$.

\subsection{Choosing the trace length}
For $x\in\mu_R$ put $t(x)=[\F_q(x):\F_q]$ and $j(x)=v_p(t(x))$.
Summing $t_R$ consecutive $q$-powers multiplies the trace of $x$
by $t_R/t(x)$. If $p\mid t_R/t(x)$, the sum vanishes at every
power of $x$. For example, when $q=2$ and $R=21$, $t_R=6$.
On $\mu_7$ the first three terms repeat, so the sum vanishes.
It therefore fails to distinguish the two
orbits of primitive seventh roots even if we test all powers.

Put $c=v_p(t_R)$ and $F_{-1}=1$. For $0\le j\le c$ define
\begin{equation}\label{eq:strata}
 T_j=(t_R/p^c)p^j,\quad R_j=\gcd(R,q^{T_j}-1),\quad
 F_j=X^{R_j}-1,\quad A_j=F_j/F_{j-1}.
\end{equation}
Since $t(x)\mid t_R$, a root $x$ lies in $\mu_{R_j}$ exactly
when $t(x)\mid T_j$, or equivalently $j(x)\le j$. Thus
$F_{j-1}\mid F_j$, $F_c=F$ and $A_j$ has simple roots
$\Omega_j=\{x\in\mu_R:j(x)=j\}$. Skip the empty strata ($A_j=1$).
Set
\[
 V_j(X)=\sum_{i=0}^{T_j-1}X^{q^i},\qquad
 \lambda(x)=\big(j(x),V_{j(x)}(x)\big).
\]
For $j(x)\le j$, grouping terms into complete orbits gives
\[
 V_j(x)=\frac{T_j}{t(x)}\Tr_{\F_q(x)/\F_q}(x).
\]
The integer quotient, taken before reduction modulo $p$, is
nonzero in $\F_p$ on $\Omega_j$ and zero on every lower stratum.
In particular $V_j$ vanishes on the lower strata and $\lambda$
is constant on each orbit.

\begin{theorem}\label{thm:all}
For $x,y\in\mu_R$ the following conditions are equivalent.
\begin{enumerate}
\item[\normalfont (i)] $\lambda(x^u)=\lambda(y^u)$ for all $0\le u<R$.
\item[\normalfont (ii)] $y=x^{q^i}$ for some $i\ge0$.
\end{enumerate}
\end{theorem}
\begin{proof}
Frobenius invariance gives (ii) $\Rightarrow$ (i).
Assume (i) and $R>1$. Taking $u=1$ gives $j(x)=j(y)=j$.
The common index of $x^u$ and $y^u$ is at most $j$, since the
degree of a power divides that of the original element. Thus
$V_j(x^u)=V_j(y^u)$ for every $u$, by (i) if the index remains
$j$ and by vanishing if it drops.

Fix a primitive $R$th root $\zeta$ and write $x=\zeta^\alpha$,
$y=\zeta^\beta$. Denote least nonnegative residues by
$[\,\cdot\,]_R$. The polynomials
\[
                 P_{\delta,j}(Z)=\sum_{i=0}^{T_j-1}Z^{[\delta q^i]_R},
                 \qquad \delta=\alpha,\beta,
\]
agree at the $R$ distinct points $\zeta^u$ and have degree less
than $R$. They are equal. In $P_{\alpha,j}$ each exponent in the
$q$-orbit of $\alpha$ has coefficient $T_j/t(x)\ne0$ in $\F_p$,
and all other coefficients vanish. Equality of supports proves (ii).
For $R=1$ both conditions hold.
\end{proof}

\subsection{A short list of power maps}
For partitions of $\mu_R$, denote common refinement by $\wedge$.
In $b^*\mathcal P$, two roots $x,y$ lie in the same block if and
only if $x^b,y^b$ lie in the same block of $\mathcal P$. For $S\subseteq\Z/R\Z$ write $\mathcal P_S$ for
the partition by the tuple $(\lambda(x^s))_{s\in S}$. Then
\begin{equation}\label{eq:pull}
 \mathcal P_S\wedge b^*\mathcal P_S=\mathcal P_{S\cup bS}.
\end{equation}
This follows from $(x^b)^s=x^{bs}$ even for nonunit $b$. Thus one
refinement can incorporate an entire set of new tests.

\begin{lemma}\label{lem:cover}
For $R>1$ put $H=\langle q\bmod R\rangle$ and $k=\ph(R)/t_R$.
One can construct a list $\D=(b_1,\ldots,b_s)$ of length
\[
 s\le2\log_2 k+\log_2 R
\]
such that every residue modulo $R$ is a product of an element of
$H$ and a subproduct of $\D$. The list contains $\ell\bmod R$ for
each prime $\ell\mid R$. Given the prime divisors of $R$ and
$q\bmod R$, we can construct $\D$ in $O(R\log(2R))$ word operations.
\end{lemma}
\begin{proof}
Start with $J=H$, recording its elements in a list and a Boolean
table by successive multiplication by $q$. Scan the residues in
order, skipping nonunits and elements of $J$. At a new unit $g$,
find the least $u>0$ with $g^u\in J$ by successive multiplication.
Append $g^{2^i}\bmod R$ for $0\le i<\lceil\log_2 u\rceil$.
The subproducts include every $g^j$ with $0\le j<u$.
Mark the disjoint translates $g^jJ$ in this range and replace
$J$ by $\langle J,g\rangle$. The marked subgroup still consists
exactly of $H$ times the available subproducts. Different
subproducts may now give the same coset, since we need only
coverage for refinement.

The indices $u\ge2$ have product $k$. Since
$\lceil\log_2 u\rceil\le2\log_2 u$, the unit part of the list has
length at most $2\log_2 k$. Each enlargement costs $O(|J|)$ for
the new $J$. These costs sum to $O(\ph(R))$ by geometric growth.
The gcd tests in the scan cost $O(R\log(2R))$ word operations.

For each prime power $\ell^A\parallel R$, append
$\ell^{2^i}\bmod R$ for $0\le i<\lceil\log_2(A+1)\rceil$.
These entries cover all divisors of $R$ by subproducts. Their number
is at most $\sum A\le\log_2 R$. Every residue $v$ is congruent to
$du$ with $d=\gcd(v,R)$ and $u$ a unit modulo $R$, since reduction
of units modulo $R$ to units modulo $R/d$ is surjective. Indeed, lift
$v/d$ modulo $R/d$ while imposing $u\equiv1$ at the primes of
$R$ absent from $R/d$. For zero take $d=R$ and $u=1$.
\end{proof}

\subsection{Simultaneous refinement}
Identify each block $C$ with $\prod_{x\in C}(X-x)$ and number the
block polynomials $P_0,\ldots,P_{r-1}$. For bit position $i$, let $P$
be the product of the $P_k$ for which bit $i$ of $k$ is one. Set
\begin{equation}\label{eq:bit}
              Z_P=R^{-1}X P'\cdot(F/P)\bmod F.
\end{equation}
At a root of $P$ we have $P'\cdot(F/P)=F'$, while the product vanishes
at the other roots of $F$. Since $xF'(x)=R\ne0$ on $\mu_R$, the
value $Z_P(x)$ is the selected bit of the block number of $x$.

\medskip
\refstepcounter{method}\label{alg:simult}
\noindent\textbf{Algorithm \themethod\ (simultaneous factorization).}
Given $R$, its prime divisors and an enumeration of $\F_q$,
compute the monic irreducible factors of $F$.
\begin{enumerate}
\item If $R=1$, return $X-1$ with $\D$ empty. Otherwise construct
$\D$ by Lemma~\ref{lem:cover} and count the cycles of
$i\mapsto qi\bmod R$.
\item For each nonempty stratum form $V_j\bmod F_j$ by reducing
exponents modulo $R_j$. Reduce once more modulo $A_j$ to obtain
$W_j$. Collect the nonconstant monic gcds
$\gcd(A_j,W_j-\eta)$ for $\eta\in\F_q$ in one list over all strata.
\item For each $b\in\D$, save the current list of $r$ blocks and
its numbering. For each of the $\lceil\log_2 r\rceil$ bits, form $Z_P$
from the \emph{saved} list. Reduce $Z_P(X^b)$ modulo $F$, then
modulo all \emph{current} blocks by a remainder tree. For each
block $Q$ with remainder $W$, put $D=\gcd(Q,W)$ and replace $Q$
by the nonconstant members of $\{D,Q/D\}$. Use the refined list
for the next bit.
\item Return the final list. One may stop as soon as the block
count equals the cycle count from step~1. Retain the entire list
$\D$ for labeling.
\end{enumerate}

\begin{theorem}\label{thm:split}
Put $\Lambda=\lceil\log_2(2R)\rceil$ and
$\cost(s)=s\log(2s)\log\log(4s)$ for $s\ge1$.
Algorithm~\ref{alg:simult} factors $X^R-1$ completely over $\F_q$ using
\begin{equation}\label{eq:splitcost}
 O\big(\cost(R)(\Lambda^3+q\Lambda)\big)
 =O\big(R(\Lambda^4+q\Lambda^2)\log(2\Lambda)\big)
\end{equation}
field operations. For fixed $q$ this is $O(R\log^4(2R)\log\log(4R))$.
\end{theorem}
\begin{proof}
For $R>1$ put $S_0=H$ and $S_i=S_{i-1}\cup b_iS_{i-1}$.
The initial partition is $\mathcal P_{S_0}$, since $\lambda$ is
constant on $q$-orbits and $1\in H$. Suppose round $i$ starts
with $\mathcal P_{S_{i-1}}$. For each bit, the gcd selects the roots $x$ for
which the saved block number of $x^{b_i}$ has a zero in that
position. All bits refer to the same numbering. Together they
classify the images by their original blocks, so~\eqref{eq:pull}
gives $\mathcal P_{S_i}$ after this round.

By Lemma~\ref{lem:cover}, $S_s=\Z/R\Z$, so Theorem~\ref{thm:all}
identifies the final blocks with the orbits. Since every block
is a union of orbits, the block count equals the cycle count
exactly when all orbits are separate. The case $R=1$ is immediate.

By Cantor and Kaltofen~\cite{CK}, multiplying two polynomials of
degree at most $s$ over any field takes $O(\cost(s))$ field
operations. Here $\cost(2s)=O(\cost(s))$ and $\cost(s)/s$ is
increasing. Thus division with remainder by Newton iteration costs
$O(\cost(s))$, and the fast extended Euclidean algorithm costs
$O(\cost(s)\log(2s))$~\cite[Chapters~9 and~11]{MCA}.
For positive degrees $s_i$ with $\sum_i s_i\le s$, we have
$\sum_i\cost(s_i)\le(\cost(s)/s)\sum_i s_i\le\cost(s)$.

The distinct $R_j$ form a divisibility chain and sum to less than
$2R$. Also $\sum_jT_j\le2t_R\le2R$. For the nonempty strata,
adding one at each position $q^i\bmod R_j$ constructs all the
$V_j\bmod F_j$ in $O(R)$ operations. Two divisions per such
stratum give $A_j$ and $W_j$ at total cost
$O(\cost(2R))=O(\cost(R))$. The $q$ scalar tests on stratum $j$
use polynomials of degree at most $\deg A_j$. Since
$\sum_j\deg A_j=R$, all these tests cost $O(q\cost(R)\Lambda)$.

For one bit, a balanced product tree forms $P$ in
$O(\cost(R)\Lambda)$ operations. It has depth $O(\Lambda)$,
and the degrees at each level sum to at most $R$. Exact division for $F/P$ and the product
$P'\cdot(F/P)$ cost $O(\cost(R))$. Differentiation, scaling and reduction
modulo $F$ take $O(R)$ operations, including the additions to form
$1,\ldots,R$. To substitute $X^b$, send position $i$ to $[bi]_R$ and add
coefficients with the same destination. This takes $O(R)$ even
when $b$ is a nonunit.

Build a balanced product tree for the current blocks and pass
remainders down the tree. A parent of degree $d$ incurs at most
two divisions, each costing $O(\cost(d))$. Thus each level costs
$O(\cost(R))$, regardless of the block sizes. The gcds and exact
quotients at the leaves cost $O(\cost(R)\Lambda)$ in total.
Each bit therefore costs $O(\cost(R)\Lambda)$. There are at most
$\Lambda$ bits per round and $O(\Lambda)$ rounds by
Lemma~\ref{lem:cover}. Since $\cost(R)=O(R\Lambda\log(2\Lambda))$,
this proves~\eqref{eq:splitcost}.
\end{proof}

\section{Projection to the prime field}\label{sec:scalar}
One coordinate of the trace over the prime field reduces the
$q$ scalar tests in Algorithm~\ref{alg:simult} to $p$. We first determine which
orbits a given coordinate distinguishes.

\subsection{The classes defined by a projection}
For $d\mid R$ put
\[
 b_d=\ord_d(p),\qquad \rho_d=\gcd(a,b_d),\qquad
 K_d=\F_{p^{\rho_d}},\qquad \rho=\rho_R,\qquad K=K_R.
\]
Then $t_d=b_d/\rho_d$. If $x$ has order $d$, its trace value
$V_{j(x)}(x)$ lies in $\F_q\cap\F_p(x)=K_d$, since
$\F_p(x)=\F_{p^{b_d}}$. For $d'\mid d$ we have
$K_{d'}\subseteq K_d\subseteq K$. The trace pairing on $K/\F_p$
is nondegenerate, so every $\F_p$-linear functional on $K$ occurs
in the following construction. For $\gamma\in K$ put
\begin{equation}\label{eq:scalar}
 \gamma_d=\Tr_{K/K_d}(\gamma),\qquad
 \lambda_\gamma(x)=
 \left(j(x),\Tr_{K/\F_p}\big(\gamma V_{j(x)}(x)\big)\right).
\end{equation}
Taking the trace from $\F_q$ with the same coefficient $\gamma$
would introduce the extra factor $a/\rho$, which can vanish in $\F_p$.

Write $x\sim_\gamma y$ when $\lambda_\gamma(x^u)=\lambda_\gamma(y^u)$
for all $0\le u<R$. Set
\[
 d_+=\prod_{\substack{\ell^A\parallel d\\p\mid t_\ell}}\ell^A,
 \qquad \mathcal Z_\gamma=\{d\mid R:\gamma_d=0\}.
\]
An empty product is one. If $\gamma_d\ne0$ write
$f_d=[\F_p(\gamma_d):\F_p]$.

\begin{theorem}\label{thm:criterion}
Let $x,y\in\mu_R$ have orders $d,d'$, respectively.
\begin{enumerate}
\item[\normalfont (i)] If $\gamma_d\ne0$, then $x\sim_\gamma y$ if and only if
$d=d'$ and $y=x^{p^s}$ for some $s\ge0$ divisible by $f_d$.
Each such class contains exactly $\rho_d/f_d$ orbits under $q$.
\item[\normalfont (ii)] If $\gamma_d=0$, then $x\sim_\gamma y$ if and only if
$\gamma_{d'}=0$ and $d_+=d'_+$.
\end{enumerate}
Consequently the refinement in Algorithm~\ref{alg:simult} starting from the
fibers of $\lambda_\gamma$ separates all orbits if and only if
\begin{align}
 f_d&=\rho_d &&(d\mid R,\ d\notin\mathcal Z_\gamma),\label{eq:test1}\\
 \sum_{\substack{d\in\mathcal Z_\gamma\\d_+=v}}\ph(d)/t_d
 &\le 1 &&(v\mid R).\label{eq:test2}
\end{align}
\end{theorem}
\begin{proof}
For $R=1$ the assertions follow from $t_1=\rho_1=1$. Let $R>1$.

\smallskip
\noindent\emph{A necessary identity.}
If $x\sim_\gamma y$, then $j(x)=j(y)=j$ by taking $u=1$.
As in Theorem~\ref{thm:all}, replace both scalar labels by zero
wherever the common index drops. Since $V_j$ vanishes there,
\[
 \Tr_{K/\F_p}\big(\gamma V_j(x^u)\big)
 =\Tr_{K/\F_p}\big(\gamma V_j(y^u)\big)
 \qquad(0\le u<R).
\]
Fix a primitive $R$th root $\zeta$. For $x=\zeta^\alpha$ of
order $d$ define
\begin{equation}\label{eq:fourier}
 D_x(Z)=\frac{T_j}{t_d}
 \sum_{s=0}^{\rho_d-1}\gamma_d^{p^s}
       \sum_{i=0}^{t_d-1}Z^{[\alpha p^s q^i]_R}.
\end{equation}
The integer $t_d$ remains a period of the $q$-powers of $x^u$
even if the order drops. Hence
\[
 V_j(x^u)=\frac{T_j}{t_d}\sum_{i=0}^{t_d-1}(x^u)^{q^i}\in K_d .
\]
Expanding the trace from $K_d$ gives
\[
 D_x(\zeta^u)=\Tr_{K_d/\F_p}\big(\gamma_d V_j(x^u)\big)
             =\Tr_{K/\F_p}\big(\gamma V_j(x^u)\big).
\]
The same formula holds for $y$. Thus $D_x$ and $D_y$ agree at
all $R$ roots and have degree less than $R$, so $D_x=D_y$.
This is a necessary condition. At powers of lower index the
fixed-length sum can vanish, so the converse must use the
actual labels at those powers.

The exponents in~\eqref{eq:fourier} are distinct. Indeed
$\alpha v\equiv\alpha w\bmod R$ holds exactly when $v\equiv w\bmod d$,
and $1,p,\ldots,p^{\rho_d-1}$ represent the cosets of
$\langle q\rangle$ in $\langle p\rangle$ modulo $d$. For $d=1$
there is one constant term. As $p\nmid T_j/t_d$, we have
$D_x=0$ exactly when $\gamma_d=0$.

\smallskip
\noindent\emph{Nonzero relative trace.}
Suppose $\gamma_d\ne0$. The support of $D_x$ is the $p$-orbit
of $\alpha$. Since $D_y=D_x\ne0$, we have $y=x^{p^s}$ for some
$0\le s<b_d$ and $d'=d$. At $[\alpha p^s]_R$ the coefficients of
$D_x$ and $D_y$ are $(T_j/t_d)\gamma_d^{p^s}$ and
$(T_j/t_d)\gamma_d$, respectively. In fact the outer index for
$D_x$ is $s\bmod\rho_d$, since $p^{\rho_d}\in\langle q\rangle$
modulo $d$ and $\gamma_d\in K_d$. Equality forces $f_d\mid s$.

Conversely, suppose $y=x^{p^s}$ and $f_d\mid s$. We must also compare the
original labels at powers of lower index. Put $z=x^u$
and let $d_1$ be its order and $j_1=j(z)$. Then $y^u=z^{p^s}$
has the same order and index. The $p^s$-power map fixes
$\gamma_d$ and hence $\gamma_{d_1}=\Tr_{K_d/K_{d_1}}(\gamma_d)$.
Thus
\begin{align*}
 \Tr_{K/\F_p}(\gamma V_{j_1}(y^u))
 &=\Tr_{K_{d_1}/\F_p}(\gamma_{d_1} V_{j_1}(z)^{p^s})\\
 &=\Tr_{K_{d_1}/\F_p}(\gamma_{d_1} V_{j_1}(z))
  =\Tr_{K/\F_p}(\gamma V_{j_1}(x^u)).
\end{align*}
This proves the converse. Since $f_d\mid\rho_d\mid a$, a
$p^{f_d}$-orbit of length $b_d/f_d$ consists of $\rho_d/f_d$
$q$-orbits of length $t_d$.

\smallskip
\noindent\emph{Zero relative trace.}
If $\gamma_d=0$ and $x\sim_\gamma y$, then $D_y=D_x=0$, so
$\gamma_{d'}=0$. Conversely, when both relative traces vanish,
every power of either root has scalar label zero. Indeed, for
$d_1\mid d$ we have $\gamma_{d_1}=\Tr_{K_d/K_{d_1}}(\gamma_d)=0$,
and likewise for $d'$. It remains to compare the indices, since vanishing of the
scalar labels alone need not identify the same class.

For $\ell^A\parallel d$, reduction of units modulo $\ell^A$ to
units modulo $\ell$ has an $\ell$-group as kernel. Since
$\ell\ne p$, it follows that $v_p(t_{\ell^i})=v_p(t_\ell)$
for $1\le i\le A$. The order of $x^u$ is $d/\gcd(d,u)$.
Taking the least common multiple of the corresponding local
orders of $q$ gives
\begin{equation}\label{eq:profile}
 j(x^u)=\max\big(\{0\}\cup
        \{v_p(t_\ell):\ell^A\parallel d,\ \ell^A\nmid u\}\big).
\end{equation}
This depends only on $d_+$ and $u$. Conversely, its zero set
consists of the multiples of $d_+$ modulo $R$ and has size
$R/d_+$. Thus the indices determine $d_+$, including the cases $d_+=1,R$.

The label $\lambda_\gamma$ is invariant under $q$-powers.
By~\eqref{eq:pull} and Lemma~\ref{lem:cover}, the final blocks
are exactly the classes of $\sim_\gamma$. In (i) the orbit count
gives~\eqref{eq:test1}. In (ii) all orders with zero relative
trace and a given $d_+$ contribute to one class. Each contributes
$\ph(d)/t_d$ orbits, giving~\eqref{eq:test2}.
\end{proof}

\begin{example}\label{ex:zero}
For $q=128$ and $R=127$, $t_R=1$ and $\rho=7$.
Every $\gamma\in\F_{128}\setminus\F_2$ has degree seven, so it
satisfies~\eqref{eq:test1} and only $d=1$ can contribute
to~\eqref{eq:test2}. The coefficients $1$ and $0$ fail the first
and second conditions, respectively. Of the $126$ valid choices,
$63$ have absolute trace zero and hence are not normal.
For $q=2$ and $R=21$, the zero functional merges the roots of
orders $1$ and $7$, since both orders have $d_+=1$.
\end{example}

\subsection{Computing the projected trace}
\begin{corollary}\label{cor:proj}
A normal element $\gamma$ of $K/\F_p$ always satisfies
\eqref{eq:test1}--\eqref{eq:test2}. Given any $\gamma\in K$
satisfying these conditions, represented in $\F_q$,
Algorithm~\ref{alg:simult} with~\eqref{eq:scalar} uses
\begin{equation}\label{eq:prime}
 O\big(\cost(R)(\Lambda^3+p\Lambda)+\rho\log(2p)\big)
\end{equation}
field operations.
\end{corollary}
\begin{proof}
For $0\le s<\rho_d$ we have
\[
 \gamma_d^{p^s}=
 \sum_{\substack{0\le i<\rho\\i\equiv s\bmod\rho_d}}\gamma^{p^i}.
\]
The sums are over disjoint nonempty subsets of a basis. They
are linearly independent over $\F_p$, so $\gamma_d\ne0$ and
$f_d=\rho_d$, even when $p\mid\rho/\rho_d$.

For any such separating coefficient, store the $\rho$ conjugates
of $\gamma$ in $O(\rho\log(2p))$
operations. For a nonempty stratum set $r=R_j$. Then $t_r\mid T_j$
and $v_p(t_r)=j$, since some $x\in\mu_r$ has $j(x)=j$. Group the
conjugates by index modulo $\rho_r$ to obtain $\gamma_r^{p^s}$. Form
\begin{equation}\label{eq:fill}
 D_j^*(X)=\frac{T_j}{t_r}\sum_{s=0}^{\rho_r-1}\gamma_r^{p^s}
             \sum_{i=0}^{t_r-1}X^{[p^s q^i]_r}.
\end{equation}
At every $x\in\mu_r$, the period $t_r$ suffices to evaluate
$V_j(x)\in K_r$. Expanding the trace as in~\eqref{eq:fourier} gives
\[
 D_j^*(x)=\Tr_{K_r/\F_p}(\gamma_r V_j(x))
         =\Tr_{K/\F_p}(\gamma V_j(x)).
\]
This holds even when the order of $x$ is less than $r$. In step~2 of
Algorithm~\ref{alg:simult} use $W_j=D_j^*\bmod A_j$ and enumerate $\eta\in\F_p$
by successive additions of one.

The coset argument in Theorem~\ref{thm:criterion} gives
$b_r=t_r\rho_r\le r$ distinct positions in~\eqref{eq:fill}.
Forming $T_j/t_r$ in $\F_p$ takes at most $T_j$ additions.
Since $\sum_jT_j\le2R$ and the distinct $R_j$ sum to less than $2R$,
all arrays together cost $O(R+\rho\Lambda)$ operations.
Apply Theorem~\ref{thm:split} with $p$ tests per stratum.
\end{proof}

\subsection{Initialization in a power basis}
For deterministic normal basis construction in the bit model,
see Giesbrecht, Jamshidpey, and Schost~\cite{GJS}.

\begin{proposition}\label{prop:normal}
Given $\F_q=\F_p[\theta]$ in a power basis, a normal element of
$\F_q/\F_p$ can be found deterministically in
\begin{equation}\label{eq:init}
 O\big(a\cost(a)\log(2a)+a^2\log(2p)\big)
\end{equation}
operations in $\F_q$. Its relative trace to $K$ is a suitable
$\gamma$ in Corollary~\ref{cor:proj}. For $\rho=1$ one may take
$\gamma=1$ directly.
\end{proposition}
\begin{proof}
Let $\sigma(v)=v^p$, $U=Y^a-1$ and
\[
             C_v(Y)=\sum_{i=0}^{a-1}\sigma^{-i}(v)Y^i
             \quad\text{in }\F_q[Y]/(U).
\]
Coefficientwise Frobenius sends $C_v$ to $C_{\sigma v}=YC_v$,
so $C_{A(\sigma)v}\equiv AC_v\pmod U$ for $A\in\F_p[Y]$.
The map $v\mapsto C_v$ is injective by its constant term.
It follows that $v$ is normal exactly when $C_v$ is a unit.
Indeed a dependence yields a nonzero annihilator of degree less
than $a$. Conversely the monic gcd $D=\gcd(U,C_v)$ is fixed by
coefficientwise Frobenius since $Y$ is a unit modulo $U$. If
$D\ne1$, then $U/D\in\F_p[Y]$ gives a dependence.

Initialize $W=U$, $w=0$, and scan $v=1,\theta,\ldots,\theta^{a-1}$
while $W\ne1$. Compute
\[
                B_0=\gcd(W,C_v^a\bmod W),\qquad D=W/B_0 .
\]
Maintain $W\in\F_p[Y]$ as a product of full primary powers of $U$.
This is why we raise $C_v$ to the integer power $a$ before
taking the gcd, even when $p\mid a$ and $U$ has repeated roots.
If $P^h\parallel W$ with $P$ irreducible over $\F_q$, then $h\le a$.
Thus $B_0$ contains $P^h$ if $P\mid C_v$ and is coprime to $P$
otherwise. In particular $\gcd(D,U/D)=1$. Coefficientwise
Frobenius sends $C_v^a$ to $Y^aC_v^a=C_v^a$ modulo $W$, so the
monic gcd $B_0$ and the quotient $D$ belong to $\F_p[Y]$.

Use the extended Euclidean algorithm to find $E\bmod U$ equal
to $1$ modulo $D$ and $0$ modulo $U/D$. Take $E=0$ if $D=1$ and $E=1$ if $D=U$.
Uniqueness gives $E\in\F_p[Y]$ for the representative of degree
less than $a$. Add the constant coefficient of $EC_v\bmod U$,
namely $E(\sigma)v$, to $w$ and replace $W$ by $B_0$. This adds
$EC_v$ to $C_w$. Inductively $C_w$ is a unit modulo $U/W$ and
zero modulo $W$, since the update leaves earlier components
unchanged and assigns a unit to every new one.

If $W\ne1$ after the scan, any root $\xi$ of $W$ satisfies
$C_v(\xi)=0$ for every basis vector. By $\F_p$-linearity the
polynomial $Z+\sum_{i=1}^{a-1}\xi^i Z^{p^{a-i}}$ would vanish on
$\F_q$, although it is nonzero of degree less than $q$. Hence
$W=1$ and $w$ is normal.

For each of at most $a$ basis vectors, the conjugates cost
$O(a\log(2p))$ operations and the modular power, gcds and
idempotent cost $O(\cost(a)\log(2a))$. This proves~\eqref{eq:init}.
The relative trace takes $O(a\log(2p))$ further operations and is
normal by the disjoint sums in Corollary~\ref{cor:proj}.
\end{proof}

\subsection{One coefficient for all lengths}
The construction in Proposition~\ref{prop:universal}
gives $\delta\in\F_q$ such that $z_n=\Tr_{\F_q/\F_{p^n}}(\delta)$
is nonzero of degree $n$ for each $n\mid a$. Choose $\gamma=z_\rho$.
For $d\mid R$ we have $\rho_d\mid\rho$, so transitivity of trace
gives $\gamma_d=z_{\rho_d}$. This verifies the hypothesis of
Corollary~\ref{cor:proj} for every divisor at once.

\section{Compatible cyclotomic coset labels}\label{sec:labels}
Return to $R=e_m$. We use power maps to match the factors from
Algorithm~\ref{alg:simult} with orbits of exponents.

\subsection{Power maps on the factors}
Number the irreducible factors of $F=X^R-1$ as $P_0,\ldots,P_{s_R-1}$.
For each $b$ in the full list $\D$ of Lemma~\ref{lem:cover} define
the index map
\begin{equation}\label{eq:maps}
 \pi_b(i)=k\qquad\Longleftrightarrow\qquad
 P_k(x^b)=0\quad\text{for a root }x\text{ of }P_i .
\end{equation}
Powering commutes with Frobenius, so $\pi_b$ is well defined.
For $R=1$ take $\D$ empty.

\begin{lemma}\label{lem:maps}
The maps $\pi_b$ for $b\in\D$ and the indices of the factors in
$\I_R$ can be computed in
$O(\cost(R)\Lambda^3)=O(R\Lambda^4\log(2\Lambda))$ field operations.
\end{lemma}
\begin{proof}
Use the final numbering in~\eqref{eq:bit}. At every root of $P_i$,
the value of $Z_P(X^b)$ is the selected bit of $\pi_b(i)$.
Its remainder modulo $P_i$ is therefore this constant.
Reduce first modulo $F$ and then modulo all the $P_i$ at once.
This costs $O(\cost(R)\Lambda)$ operations per bit and multiplier
by Theorem~\ref{thm:split}. There are at most $\Lambda$ bits and
$O(\Lambda)$ multipliers, including any skipped by early stopping.

If $\gcd(b,R)>1$, the image of $x\mapsto x^b$ lies in a proper
subgroup of $\mu_R$. Conversely, for a root of order $d<R$, choose a prime
$\ell\mid R/d$. The root lies in $\mu_{R/\ell}$, the image of
the $\ell$th power map, and $\ell\bmod R$ occurs in $\D$.
Thus the indices outside all nonunit images correspond precisely
to $\I_R$. For $R=1$ this leaves $X-1$.
\end{proof}

Fix $P_*\in\I_R$ and use the notation of
Proposition~\ref{thm:labels}.

\begin{proposition}\label{prop:mapsfromall}
From $P_*$ and the maps~\eqref{eq:maps} one can construct a
table of references $J(i)=\Min_{\F_q}(\beta^i)$, $0\le i<R$,
in $O(R\Lambda)$ additional word operations.
\end{proposition}
\begin{proof}
Set $J(i)=P_*$ on the $q$-orbit of $1\bmod R$. Process the
multipliers $b$ in order. For every entry $J(i)=P_k$ present at
the start of the round, retain that entry and~set
\[
                        J([bi]_R)=P_{\pi_b(k)} .
\]
By~\eqref{eq:maps} the right side is $\Min_{\F_q}(\beta^{bi})$,
so repeated writes agree. For $R>1$, the positions filled after
round $j$ form the set $S_j$ in the proof of Theorem~\ref{thm:split}. They
eventually exhaust $\Z/R\Z$. Initialization and each round take
$O(R)$ word operations, giving $O(R\Lambda)$ in total. For $R=1$
the initial position zero suffices.

Scan the completed table in increasing order of index, independently
of the order of writes. If a factor first occurs at $s$, its order is
$R/\gcd(s,R)$. For a core of order $e$ all occurrences are
multiples of $R/e$, so $s/(R/e)=b_G$. A single scan thus
recovers all the orders and labels.
\end{proof}

For the simultaneous comparison, compute the data of
Proposition~\ref{prop:pre}, run Algorithm~\ref{alg:simult} with the projection
of Corollary~\ref{cor:proj} at $R=e_m$, and compute the maps
before discarding any factors. Use Proposition~\ref{prop:mapsfromall}
to assign the labels for the same choice of $P_*$ as in Algorithm~\ref{alg:adaptive}.
Retain exactly the polynomials $G$ with $h(G)=1$ and attach the
$H_e$. By Propositions~\ref{prop:storage} and~\ref{thm:labels} this gives the same output.
Theorem~\ref{thm:split}, Lemma~\ref{lem:maps} and
Theorem~\ref{thm:density} bound this computation, for fixed $q$,
by $O_q(BL^4\log(2L))$ field operations. Here each round processes up to $\Lambda$ bits and uses a remainder tree for every bit.

\section{A trace test using only unit powers}\label{sec:unit}
For $e>1$ prime to $p$, put $U=(\Z/e\Z)^\times$ and
$H=\langle q\bmod e\rangle$. Fix a primitive $e$th root $\zeta$.
For $A\subseteq\Z/e\Z$ write $P_A=\sum_{i\in A}X^{[i]_e}$.
The values of the trace function $T(xH)=P_H(\zeta^x)$ on $U/H$
are Gauss periods~\cite{Gao} and need not be distinct.

\begin{theorem}\label{thm:unit}
If $h_e>1$, then $T$ vanishes identically. If $h_e=1$, then $T$
is nonzero~and
\[
           \{b\in U:T(bxH)=T(xH)\text{ for all }x\in U\}=H .
\]
\end{theorem}
\begin{proof}
If $h_e>1$, the coefficient of degree $t_e-1$ in every member
of $\I_e$ vanishes by~\eqref{eq:core}. This gives $T=0$.
Suppose $h_e=1$. For primes $\ell$ with $\ell^2\mid e$ put
\[
 K_\ell=\{1+je/\ell\bmod e:0\le j<\ell\},\qquad
 K_0=\prod_{\ell^2\mid e}K_\ell .
\]
Since $e\mid(e/\ell)^2$, multiplication in $K_\ell$ adds
indices modulo $\ell$. The product is direct because the orders
are pairwise coprime. A nontrivial $K_0\cap H$ would contain
some $K_\ell$, the unique subgroup of order $\ell$ in $K_0$.
Each $xK_\ell$ for $x\in H$ is the additive coset
$x+(e/\ell)\Z/e\Z$. Partitioning $H$ into such cosets would
express the minimal polynomial of $\zeta$ as a product of
$X^\ell-\zeta^{\ell x}$ over the algebraic closure. All its
exponents would be divisible by $\ell$, contrary to $h_e=1$.
Thus $K_0\cap H=\{1\}$.

Suppose that $b\notin H$ stabilizes $T$. Then $A=P_H-P_{bH}$
vanishes on every primitive root. For each prime $\ell\mid e$ choose
$\delta_\ell$ of additive order $\ell$ modulo $e$.
In $\F_q[X]/(X^e-1)$ we have
\begin{equation}\label{eq:diff}
            A(X)\prod_{\ell\mid e}(1-X^{-\delta_\ell})=0 .
\end{equation}
Indeed, at any root of proper order $v\mid e$ the factor for
a prime $\ell\mid e/v$ vanishes, and $X^e-1$ is squarefree.
The coefficient of $X$ after reduction in~\eqref{eq:diff} is
the alternating sum of $\mathbf 1_H-\mathbf 1_{bH}$ at
$1+\sum_{\ell\in J}\delta_\ell$ over all subsets $J$ of the
prime divisors.

For $\ell\parallel e$, choose $\delta_\ell$ congruent to $-1$
modulo $\ell$ and divisible by $e/\ell$. Every subset containing
this prime gives a nonunit and contributes zero. For the remaining
primes, the residues are
$\prod_{\ell\in J}(1+\delta_\ell)$, since mixed products vanish
modulo $e$. In each coordinate we may select any nonidentity
$1+\delta_\ell\in K_\ell$. These vertices are distinct. Only the
empty subset contributes from $H$, with coefficient one.
The coset $bH$ meets $K_0$ in at most one point $y$, necessarily
different from $1$. If there is no intersection, the coefficient
is one. If $y$ has a nonidentity coordinate at an odd prime
$\ell$, choose $1+\delta_\ell$ different from both $1$ and that
coordinate to exclude $y$. Otherwise the only nonidentity
coordinate is at $2$, and $y$ occurs for $J=\{2\}$. The sign of
this term cancels the minus sign on $P_{bH}$, giving coefficient
two. Here $4\mid e$, so $p\ne2$. In all cases the coefficient
is nonzero, contradicting~\eqref{eq:diff}. If $T$ vanished
identically, the same calculation with $A=P_H$ would leave only
the empty subset. This also rules out vanishing when $U=H$.
\end{proof}

For $h_e=1$, equality of all translates at $xH,yH$ implies
that $yx^{-1}$ stabilizes $T$. Thus the unit part of
Lemma~\ref{lem:cover} suffices on $\Phi_e$, giving at most
$2\log_2(\ph(e)/t_e)$ rounds after the initial trace partition.
For a bit test use $P'\cdot(\Phi_e/P)$, which equals
$\Phi_e'(x)\ne0$ on selected roots and zero on the other roots
of $\Phi_e$. Unit powers preserve these roots, so after substitution we may reduce
first modulo $X^e-1$ and then modulo~$\Phi_e$.

\begin{corollary}\label{cor:layer}
Fix $\F_q$ and let $p\nmid d$. Put $e=e_d$, $h=d/e$, $b=\ph(e)$
and $L_e=\lceil\log_2(2b)\rceil$. The shared factorization
\[
        \Phi_d(X)=\Phi_e(X^h)=\prod_{G\in\I_e}G(X^h)
\]
and coset labels relative to a single primitive $d$th root can
be computed deterministically in $O_q(bL_e^4\log(2L_e))$ field
operations, with integer preprocessing counted separately.
\end{corollary}
\begin{proof}
Proposition~\ref{prop:layer} gives the factorization and $h_e=1$.
For $e=1$ the core is $X-1$. Otherwise apply the unit refinements
above. By the prime product formula, $e/b\le1+\log_2 e$
(the $i$th prime divisor is at least $i+1$), and $e\le2b^2$
by checking prime powers. Thus $\cost(e)=O(\cost(b)L_e)$.
The construction of $\Phi_e$ in Proposition~\ref{prop:seed} costs
$O(\cost(e))$. Form $P_H$ in a length-$e$ array, reduce it
once modulo $\Phi_e$, and take gcds for its $q$ possible values.
This initial partition costs $O(\cost(e)+q\cost(b)L_e)$.
There are $O(L_e^2)$ bit tests. Each costs
$O(\cost(b)L_e+\cost(e))$, including the substitution and the
remainder tree.

To label the factors, number the final factors $P_i$ of
$\Phi_e$ from zero. For each binary position let $P$ be the
product of the factors whose numbers have a one at that position.
For a unit multiplier $u$, let $\pi_u(i)$ be the index of the
factor containing $x^u$ for a root $x$ of $P_i$. Then
\[
 \text{the selected bit of }\pi_u(i)\text{ is one}
 \quad\Longleftrightarrow\quad
 \big(P'\cdot(\Phi_e/P)\big)(X^u)\bmod P_i\ne0 .
\]
Indeed the value at $x$ is $\Phi_e'(x^u)\ne0$ if $P(x^u)=0$,
and zero otherwise. This is a polynomial zero test. In contrast
to~\eqref{eq:bit}, the nonzero remainder need not be a scalar.
For example, over $\F_2$ with $e=7$, $P=X^3+X+1$ and $u=1$,
the remainder modulo $P$ is $X+1$. All zero tests together scan
at most $b$ coefficients per bit and multiplier.

Choose $P_*\in\I_e$ and propagate from its orbit as in
Proposition~\ref{prop:mapsfromall}, restricting the table to the
unit positions. Subproducts of the unit list cover $U/H$, and
the same bound pays for the maps even if refinement stopped early.
A root of $P_*(X^h)$ specifies the common primitive $d$th root.
Its $h$th power is a root of $P_*$, so this choice agrees with
the table on the reduced layer.
The reduction of units modulo $d$ to units modulo $e$ has fibers
of size $h$, and each orbit upstairs is the full inverse image
of the corresponding orbit. Thus each least representative
modulo $e$ is also the least representative modulo $d$.
\end{proof}

\section{Randomized splitting on a single layer}\label{sec:random}
As an independent check, we use equal-degree
splitting~\cite{CZ} with random elements of the fixed algebra
of Frobenius~\cite{Ber}. Fix $e\in\E(m)$, put $D=\ph(e)$ and
$k=D/t_e$, and let $\mathcal O_e$ consist of all $q$-orbits
modulo $e$, including those of nonunits. For independent uniform
$c_C\in\F_q$ form
\[
 V=\sum_{C\in\mathcal O_e}c_C\sum_{i\in C}X^{[i]_e}
                         \pmod{\Phi_e}.
\]

\begin{lemma}\label{lem:uniform}
The $k$ residues of $V$ at the irreducible factors of $\Phi_e$
are independent and uniformly distributed in $\F_q$. Each tuple has exactly
$q^{|\mathcal O_e|-k}$ preimages.
\end{lemma}
\begin{proof}
In $\F_q[X]/(X^e-1)$ the $q$th power map permutes the monomials,
so the orbit sums form a basis of its fixed subspace.
In the Chinese remainder decomposition for $\Phi_e$ and its
coprime complement, $v\mapsto(v,0)$ is an equivariant section.
Projection onto the first factor is therefore surjective on fixed
elements. For $e=1$ it is the identity. The fixed field in each
of the $k$ components is $\F_q$, so the resulting linear map
onto $\F_q^k$ has kernel of dimension $|\mathcal O_e|-k$.
This argument also applies when $p$ divides an orbit length.
\end{proof}

Draw a fresh independent sample each round and split by gcds. For odd $q$
the label $V^{(q-1)/2}$ gives a pairwise collision probability
of $q^{-2}+2((q-1)/(2q))^2\le1/2$. For $q=2^a$ use
$\sum_{i=0}^{a-1}V^{2^i}\bmod\Phi_e$. In each component this
applies $\Tr_{\F_q/\F_2}$ to the scalar value and gives collision
probability $1/2$ by surjectivity. A trace from the full component
field would introduce an extra factor $t_e$ and could vanish
identically. Stop when every block has degree $t_e$, which
certifies irreducibility. For $k=1$ no sample is needed.

By independence across rounds and a union bound, the probability
of an unresolved pair after $j$ rounds is at most
$\binom{k}{2}2^{-j}$. Summing the minimum of this bound and one gives
at most $\lceil2\log_2 k\rceil+2$ rounds in expectation.
With $K_0=\sum_{e\in\E(m)}\ph(e)/t_e$, the probability that
any layer needs more than $j$ rounds is at most
$\binom{K_0}{2}2^{-j}$, even for dependent layers.

Each round forms $V$ in $O(\cost(e))$ operations and computes its
label modulo $\Phi_e$ in $O(\cost(D)\log(2q))$ operations. A
remainder tree followed by gcds at the current blocks costs
$O(\cost(D)\log(2D))$, as in Theorem~\ref{thm:split}.
Constructing $\Phi_e$ from $\Phi_1$ by adjoining prime powers costs
$O(\cost(e)\log(2e))$, using
$\Phi_{\ell v}(X)=\Phi_v(X^\ell)/\Phi_v(X)$ for $\ell\nmid v$
and $\Phi_{\ell^j v}(X)=\Phi_{\ell v}(X^{\ell^{j-1}})$ in this
case. Since $e\le R=O(B)$, $e/\ph(e)\le1+\log_2 e$ and
$\sum_{e\in\E(m)}\ph(e)=B$, we have
\[
 \sum_{e\in\E(m)}\cost(e)=O(BL^2\log(2L)),\qquad
 \sum_{e\in\E(m)}\cost(\ph(e))=O(BL\log(2L)).
\]
We charge one operation per uniform scalar sample. Since each layer
takes $O(L)$ rounds in expectation, the expected cost of constructing
and splitting all the $\Phi_e$ is
\[
                     O\big(BL^2(L+\log(2q))\log(2L)\big).
\]

\smallskip
\noindent\emph{The first-factor control.}
The method called Random in Section~\ref{sec:checks} keeps only a
smallest nonempty proper fiber of the original scalar $V$ at
each successful step. Given the computation so far, a fresh
sample restricts to independent uniform values on the $s>1$
remaining factors. A trial fails with probability $q^{1-s}$,
so at most two trials are needed in expectation per successful
cut in the ideal independent model. The timing code uses seeded
pseudorandom samples and raises an error if the total trial
count exceeds $256$. Neither the control nor this cutoff enters
the deterministic bound.

\section{Verification and internal comparisons}\label{sec:tests}
We used Python 3.12.16, \texttt{python-flint} 0.9.0 and FLINT
3.6.0~\cite{Flint}. In this section the general factorization
routine is used for independent verification. Section~\ref{sec:checks} times it as a separate competitor.

\subsection{Checks of the two main steps}
For the twelve fields with
\[
         q\in\{2,3,4,5,7,8,9,11,13,16,25,27\}
\]
and $1\le n\le128$, Algorithm~\ref{alg:adaptive} agreed with the simultaneous
method of Sections~\ref{sec:trace}--\ref{sec:labels} on all
$1536$ inputs. We repeated this comparison with all shortcuts
disabled. We expanded the records, compared $12\,713$ factors
and their multiplicities with general factorization, and verified
the labels by evaluation and a scan of $76\,800$ exponent positions.
We also checked $54$ specifications of the top polynomial. For
$14$ larger inputs, the checks included multiplication of the lists
and $1120$ label evaluations by modular composition.

For a separate test, take $q\in\{2,3,4,5,7,8,9,16\}$ and
$3\le R\le96$, with $p\nmid R$ and $2\le k\le9$. In each of
$355$ cases we enumerated every subset of at least two primitive
orbits. A direct computation in a field defined by one factor
of $\Phi_R$ identified the orbits and the values of $T$ for
each exponent. Of $11\,222$ subsets, $9761$ gave a proper
overlap and $1461$ gave equality of the two supports. In $188$
of the latter cases the selected $\delta$ satisfied
$T(x)=T(x^\delta)$ on all of $\Omega$, so a nonunit power was
essential for this witness search. The degree of the retained
factor agreed with the smaller part or smallest nonempty fiber
computed independently on the exponent sets.

For these eight fields and all admissible $1\le R\le45$ we
used every possible $P$ and every step $0\le v<R$. Companion
matrix iteration checked~\eqref{eq:period} for $597$ choices of
$(q,R,P)$. All $15\,750$ recovered polynomials had the prescribed
degree and vanished at $\beta^v$, including $524$ tests with
$p\mid t/d$. Direct linear elimination checked $12\,690$ systems
of order at most nine. With the recursive cutoff reduced to one,
the Euclidean matrices agreed with ordinary division for every
binary input pair with first degree $1\le N\le7$, smaller
second degree (including the zero polynomial) and $0\le h\le N$,
a total of $167\,480$ comparisons. The production cutoff is
$20$. For binary recurrences of degree at most $512$ the default
implementation uses shift and exclusive-or operations on packed
coefficients. Both cutoffs are absolute constants.

Finally, for $q\in\{2,3,4,5,7,8,9,16,25,27,32,64\}$ and
$2\le R\le100$ prime to $p$, we tested
Corollary~\ref{cor:vary} at $735$ lengths and verified the
stabilizer condition at all $26\,480$ units. None of the
exhaustive checks is used as a hypothesis in the algorithms.

\subsection{Additional checks of boundary cases}
The script \texttt{audit\_v10.py} uses an independent test for
an admissible substitution exponent $h\mid d$. The orbit of a
primitive $d$th root maps onto the orbit of its $h$th power.
The inverse image in $\mu_d$ has size $h t_{d/h}$ and contains
the original orbit. Thus $t_d=h t_{d/h}$ characterizes equality,
equivalently an expression $G(X^h)$ for the original factor.
In this case every lift is primitive, giving
$\ph(d)=h\ph(d/h)$. We tested both identities for every $h\mid d$,
$d\mid m$, with $m\le4096$ prime to $q$, for the twelve fields
in the first comparison of this section and
$q=32,49,64,81,121,125$. All $51\,294$ inputs agreed with the
computed core orders and exponent lists. The check included
$349\,920$ pairs $(m,d)$ counted across fields and $418$ instances
of doubling at $m$ in~\eqref{eq:w}.

For $p=2,3,5,7,11,13$ and $2\le e\le120$ prime to $p$ with
$h_e=1$ over $\F_p$, we tested the selector in
Corollary~\ref{cor:layer} on $442$ layers. For individual
factors $P$, $1361$ of $1405$ selected remainders modulo $P$
were nonconstant. For every bit and source factor we compared
the nonzero test with direct composition of $P(X^u)$ modulo
the source factor, using all units for $e\le42$ and units
$1\le u\le6$ otherwise. All $21\,330$ comparisons agreed.

For $(p,b)=(2,4),(2,6),(3,4),(2,7),(3,3),(5,2)$ we worked in
$\F_{p^b}$ for all $a\mid b$, $R\mid p^b-1$ and $\gamma\in K$
as in Section~\ref{sec:scalar}. The partitions obtained by evaluating
the labels at all powers agreed with Theorem~\ref{thm:criterion}
in all $1338$ cases, including $500$ with at least one vanishing
relative trace. Finally, for $p=2,3,5$ and $1\le e\le27$ prime
to $p$ with $p^{|\mathcal O_e|}\le4096$, we enumerated all
$12\,836$ coefficient vectors across $46$ layers over $\F_p$.
The histogram of residue tuples agreed with Lemma~\ref{lem:uniform}
also on layers with $h_e>1$, where its proof still applies.

For Corollary~\ref{cor:shared-gr} we used all $246$ pairs $(q,m)$ with
$q\in\{2,3,4,5,8,9,25,27\}$, $1\le m\le48$ and $p\nmid m$.
For each pair we took $\nu=0,1,2$ and $s=1,2,3,5$, lifting the
coefficients of the field modulus to $0,\ldots,p-1$. The $17\,784$
blocks multiplied back to $X^n-1$ in all $2952$ cases. We checked
the lifted divisors, maximal substitution exponents and slot counts.
Counting once per $(q,m,\nu)$ and residue factor, omitting the
twist changes $766$ of $4446$ labels. We obtained the same count
by applying $p^{-\nu}$ modulo $m$ to the exponent orbits.

For an independent comparison we factored $X^m-1$ over $\F_q$
with FLINT and identified the labels by evaluation and orbit
enumeration. We lifted the full primary factors $f^{p^\nu}$ one
digit at a time, solving for simultaneous corrections by the
Chinese remainder theorem with cofactor inverses from extended
Euclid. This uses no core decomposition or derivative formula.
All blocks agreed coefficientwise with the shared lifts. We also
repeated the comparison with different lifts of the defining
polynomial and of the intermediate monic factors. The two methods
again agreed within each presentation. These checks do not enter
the timing tables.

\subsection{Comparison with identical output}
Table~\ref{tab:primary} reports wall times on a shared AMD EPYC
9V74 with one FLINT thread. Each method starts with the ground
field and $n$. We time the integer processing, all work for
choosing a primitive factor, coefficient recovery, normalization
and assembly of the shared output. Field initialization, imports,
serialization and checking the answers are excluded. We rotated
the execution order and checked equality of the complete returned
records apart from diagnostics after each trial. All methods use
the same choice of $P_*$ and the same ground field encoding.

\begin{table}[tbp]
\caption{Median time in milliseconds over five runs.
Here $n_*=63\cdot3^{20}$, $t=t_R$, and a dash indicates that
the direct comparison was outside its prescribed range.}
\label{tab:primary}
\centering
\small
\setlength{\tabcolsep}{3.2pt}
\begin{tabular*}{\linewidth}{@{\extracolsep{\fill}}rrrrrrrr@{}}
\toprule
$q$ & $n$ & $t$ & Simult. & Direct & Halving & Random & Adaptive\\
\midrule
2 & 1023 & 10 & 72.555 & 7.238 & 9.245 & 1.507 & 0.906\\
2 & 4095 & 12 & 645.413 & 40.065 & 68.178 & 7.479 & 3.576\\
2 & 8191 & 13 & 1023.936 & 89.166 & 107.292 & 23.918 & 8.386\\
2 & 16383 & 14 & 3628.659 & 211.621 & 466.668 & 39.284 & 13.115\\
\midrule
2 & 4097 & 24 & 286.984 & 131.835 & 45.729 & 8.554 & 8.402\\
2 & 4033 & 36 & 213.524 & 381.203 & 49.968 & 9.356 & 7.652\\
2 & 4365 & 48 & 339.968 & 754.702 & 54.325 & 6.223 & 5.411\\
2 & 3965 & 60 & 289.055 & 977.634 & 63.015 & 7.398 & 6.874\\
\midrule
2 & 4093 & 4092 & 8.505 & --- & 1.849 & 1.970 & 1.926\\
2 & 1627 & 542 & 8.280 & --- & 7.106 & 3.877 & 4.208\\
3 & 1759 & 586 & 9.156 & --- & 10.881 & 6.638 & 6.071\\
\midrule
3 & 728 & 6 & 76.963 & --- & 13.785 & 2.085 & 1.502\\
4 & 255 & 4 & 77.930 & --- & 6.085 & 2.891 & 1.321\\
5 & 624 & 4 & 89.363 & --- & 12.464 & 2.267 & 1.661\\
\midrule
2 & $n_*$ & 6 & 1.923 & 0.295 & 0.374 & 0.132 & 0.099\\
\bottomrule
\end{tabular*}
\end{table}

\emph{Simult.} uses the prime-field projection in Algorithm~\ref{alg:simult}
and the power maps of Section~\ref{sec:labels}.
\emph{Direct} is a binary implementation for $t\le60$ using
shift-based multiplication, including construction of the
splitting field, a table of powers, and successive multiplications
by conjugate linear factors. \emph{Halving} omits the two
preliminary tests in Section~\ref{sec:budget} and retains the
other shortcuts. \emph{Random} replaces only the initial search.
It draws fresh uniform coefficients on the monomial orbits modulo
$R$ as in Lemma~\ref{lem:uniform}, takes the smallest nonempty
proper scalar fiber when possible and repeats until degree $t$.
The program uses recorded pseudorandom seeds. \emph{Adaptive}
is Algorithm~\ref{alg:adaptive}. All parameters in Section~\ref{sec:budget} were
kept fixed for these experiments.

At $q=2$, $n=4095$, the deterministic search without preliminary
tests takes the total time from $645.4$ to $68.2$ ms. The bounded
search accepts its 21st tested polynomial and the total falls to
$3.6$ ms. At $n=4093$ the primitive layer is already irreducible.
At $n=n_*$ we have $R=63$, $B=57$ and $153$ distinct factors,
so the times describe the shared output. In the binary case
$n=1627$ the random search has the lower median. For
Example~\ref{ex:1955}, a separate nine-run experiment with four methods gave
$60.329$, $14.470$, $2.948$ and $6.075$ ms for simultaneous
refinement, halving, random search and Algorithm~\ref{alg:adaptive}, respectively.

\begin{table}[tbp]
\caption{All $n$ prime to $p$ in the indicated intervals.
A win means a smaller median for Algorithm~\ref{alg:adaptive}. Ratios divide
the comparison time by the adaptive time.}
\label{tab:intervals}
\centering
\small
\setlength{\tabcolsep}{3.5pt}
\begin{tabular*}{\linewidth}{@{\extracolsep{\fill}}rclrrrr@{}}
\toprule
$q$ & Interval & Method & Wins & Min. & Median & Max.\\
\midrule
2 & $[513,1023]$ & Simult. & $256/256$ & 1.985 & 8.849 & 77.854\\
2 & $[513,1023]$ & Random & $202/256$ & 0.659 & 1.150 & 3.800\\
3 & $[385,576]$ & Simult. & $128/128$ & 1.344 & 5.938 & 27.623\\
3 & $[385,576]$ & Random & $99/128$ & 0.652 & 1.095 & 2.012\\
\bottomrule
\end{tabular*}
\end{table}

In Table~\ref{tab:intervals} each of the three methods ran first
once per input. We first took the median of three measurements
for each input and method and then summarized the ratios across
inputs. Among these $384$ inputs, $52$ had $k=1$, the candidate
test succeeded on $13$, and orbit sums sufficed on $319$.
To exercise the transition separately, we scanned the odd $R>1$
with $e_R=R$ over $\F_2$ in increasing order. The first transition,
at the 832nd such length, was Example~\ref{ex:1955}.
These observations concern particular implementations and input
ranges. Close timing ratios are sensitive to system load, and
the time measurements do not establish an asymptotic separation.

\section{External comparisons in detail}\label{sec:detail}
We use the input blocks and timing conventions of
Section~\ref{sec:checks}. Each ratio divides the
comparison median by the corresponding median for Algorithm~\ref{alg:adaptive}.
A win means a strict inequality in favor of Algorithm~\ref{alg:adaptive}. All
tables use the raw nanosecond records, with rounding only for
presentation. The internal comparisons in
Section~\ref{sec:tests} used different timing runs. We never
pair timings across batches with different competitors.

\subsection{Fields and output conversion}
Table~\ref{tab:byfield} separates the fields. The shared-output
experiment uses the same Python code on both sides after the
first polynomial is chosen. The dense PARI comparison computes
each layer with a separate library call within one GP function.
The factors are lifted and their coefficient vectors reversed to
obtain constant-term-first order before conversion and sorting.
For FLINT we convert the coefficients of the factors returned by
the general routine and retain the multiplicities.

\begin{table}[tbp]
\caption{Ratios by field. FLINT, Random and PARI use dense output.
Hybrid uses shared output with labels.}
\label{tab:byfield}
\centering\small
\setlength{\tabcolsep}{3pt}
\begin{tabular*}{\linewidth}{@{\extracolsep{\fill}}clrrrr@{}}
\toprule
& &\multicolumn{2}{c}{$q=2$}&\multicolumn{2}{c}{$q=3$}\\
\cmidrule(lr){3-4}\cmidrule(l){5-6}
Block & Method & Wins & Median & Wins & Median\\
\midrule
I & FLINT & 256/256 & 31.654 & 128/128 & 14.893\\
II & FLINT & 256/256 & 57.305 & 128/128 & 22.980\\
I & Random & 208/256 & 1.134 & 100/128 & 1.096\\
II & Random & 184/256 & 1.154 & 92/128 & 1.083\\
\midrule
I & PARI & 105/256 & 0.891 & 27/128 & 0.547\\
II & PARI & 86/256 & 0.828 & 23/128 & 0.498\\
III & PARI & 33/96 & 0.629 & 16/96 & 0.296\\
\midrule
I & Hybrid & 205/256 & 1.201 & 80/128 & 1.042\\
II & Hybrid & 180/256 & 1.107 & 56/128 & 0.971\\
III & Hybrid & 45/96 & 0.986 & 25/96 & 0.771\\
\bottomrule
\end{tabular*}
\end{table}

To assess sensitivity to the common encoding, we stop the library
timer as soon as the native factor list is available. For FLINT this
includes forming the input polynomial. For PARI it includes finding
the divisors, factoring their layers and concatenating the lists.
We keep all conversion and sorting costs for Algorithm~\ref{alg:adaptive}.
The asymmetric comparison in Table~\ref{tab:native} therefore favors
the external routines. These measurements still include calls
through their Python interfaces.

\begin{table}[tbp]
\caption{Library times through native output divided by total dense
times for Algorithm~\ref{alg:adaptive}.}
\label{tab:native}
\centering\small
\setlength{\tabcolsep}{3pt}
\begin{tabular*}{\linewidth}{@{\extracolsep{\fill}}clrrrr@{}}
\toprule
& &\multicolumn{2}{c}{All inputs}&\multicolumn{2}{c}{$k\ge16$}\\
\cmidrule(lr){3-4}\cmidrule(l){5-6}
Block & Library & Wins & Median & Wins & Median\\
\midrule
I & FLINT & 384/384 & 23.029 & 41/41 & 5.098\\
II & FLINT & 384/384 & 44.184 & 48/48 & 8.246\\
I & PARI & 109/384 & 0.670 & 36/41 & 1.599\\
II & PARI & 86/384 & 0.588 & 36/48 & 1.323\\
III & PARI & 46/192 & 0.322 & 26/43 & 1.336\\
\bottomrule
\end{tabular*}
\end{table}

\subsection{Larger lengths}
Table~\ref{tab:bins} breaks down block III. We used Python's
\texttt{random.Random} with a single seed $20261229$, visiting $b$
in increasing order and $q=2,3$ in that order at each $b$.
In each cell we applied \texttt{sample} to the increasing list of
admissible lengths. Sampling preceded measurement. The archive
gives the actual lengths and the trial permutations. The counts
for $k\ge16$ can be small in a single cell. In particular the
pooled counts by field need not describe each size range.

\begin{table}[tbp]
\caption{Dense comparison with PARI in block III, by field and
range $2^b\le n<2^{b+1}$.}
\label{tab:bins}
\centering\small
\setlength{\tabcolsep}{2pt}
\begin{tabular*}{\linewidth}{@{\extracolsep{\fill}}rrrrrrrr@{}}
\toprule
& &\multicolumn{2}{c}{All inputs}&\multicolumn{2}{c}{$k<16$}&\multicolumn{2}{c}{$k\ge16$}\\
\cmidrule(lr){3-4}\cmidrule(lr){5-6}\cmidrule(l){7-8}
$b$ & $q$ & Wins & Median & Wins & Median & Wins & Median\\
\midrule
11 & 2 & 12/32 & 0.714 & 5/23 & 0.498 & 7/9 & 2.004\\
11 & 3 & 6/32 & 0.306 & 3/25 & 0.271 & 3/7 & 0.912\\
12 & 2 & 16/32 & 1.031 & 5/18 & 0.481 & 11/14 & 2.903\\
12 & 3 & 3/32 & 0.274 & 2/26 & 0.265 & 1/6 & 0.438\\
13 & 2 & 5/32 & 0.395 & 3/28 & 0.384 & 2/4 & 1.126\\
13 & 3 & 7/32 & 0.331 & 5/29 & 0.326 & 2/3 & 3.090\\
\bottomrule
\end{tabular*}
\end{table}

\subsection{Individual examples and checks}
Table~\ref{tab:cases} gives the entire separate series of examples
for the PARI comparison. These inputs illustrate different degrees
and search paths. They are excluded from the block summaries.
The pair $(2,4095)$ was also selected independently for block III,
which uses only its own measurements. The bounded tests in
Algorithm~\ref{alg:adaptive} used the same parameters in every batch.
The randomized scalar tests have a guard of $256$ attempts that
raises an error. No trial reached this error. PARI was seeded
separately for its two tasks. FLINT's general routine uses its
internal state.

\begin{table}[tbp]
\caption{Individual examples, median milliseconds over six trials.
The two columns headed $A$ time Algorithm~\ref{alg:adaptive} at the corresponding
output stage. Here $t=t_R$ and $k=\ph(R)/t$.}
\label{tab:cases}
\centering\small
\setlength{\tabcolsep}{2pt}
\begin{tabular*}{\linewidth}{@{\extracolsep{\fill}}rrrrrrrr@{}}
\toprule
& & & &\multicolumn{2}{c}{Dense}&\multicolumn{2}{c}{Shared}\\
\cmidrule(lr){5-6}\cmidrule(l){7-8}
$q$&$n$&$t$&$k$&$A$&PARI&$A$&Hybrid\\
\midrule
2 & 7 & 3 & 2 & 0.063 & 0.086 & 0.056 & 0.110\\
2 & 15 & 4 & 2 & 0.124 & 0.119 & 0.109 & 0.201\\
2 & 31 & 5 & 6 & 0.137 & 0.095 & 0.121 & 0.152\\
2 & 63 & 6 & 6 & 0.212 & 0.251 & 0.165 & 0.215\\
2 & 127 & 7 & 18 & 0.163 & 0.234 & 0.147 & 0.162\\
2 & 255 & 8 & 16 & 0.400 & 0.627 & 0.367 & 0.361\\
2 & 511 & 9 & 48 & 0.572 & 1.062 & 0.523 & 0.550\\
2 & 1627 & 542 & 3 & 3.381 & 0.962 & 3.358 & 3.326\\
2 & 1955 & 88 & 16 & 6.697 & 2.932 & 6.615 & 3.272\\
2 & 2779 & 132 & 18 & 14.325 & 4.103 & 14.259 & 5.186\\
2 & 3965 & 60 & 48 & 6.048 & 7.368 & 5.977 & 5.050\\
2 & 4033 & 36 & 108 & 8.250 & 53.841 & 8.176 & 4.777\\
2 & 4093 & 4092 & 1 & 2.307 & 0.703 & 2.277 & 2.924\\
2 & 4095 & 12 & 144 & 4.803 & 13.458 & 4.511 & 3.750\\
2 & 4097 & 24 & 160 & 9.130 & 26.781 & 8.994 & 4.728\\
2 & 4365 & 48 & 48 & 5.289 & 9.432 & 5.216 & 4.480\\
2 & 5785 & 132 & 32 & 34.132 & 14.894 & 34.037 & 16.997\\
2 & 8191 & 13 & 630 & 8.469 & 31.945 & 7.892 & 7.529\\
2 & 16383 & 14 & 756 & 13.964 & 60.192 & 12.772 & 13.506\\
\midrule
3 & 728 & 6 & 48 & 1.389 & 1.183 & 1.300 & 1.452\\
3 & 1759 & 586 & 3 & 5.816 & 1.209 & 5.790 & 3.289\\
\midrule
5 & 624 & 4 & 48 & 2.191 & 1.060 & 2.061 & 2.099\\
\bottomrule
\end{tabular*}
\end{table}

In the external comparisons, the scripts check equality of sorted
dense arrays with multiplicities and test the total degree. They also
compare the complete shared records when both methods return labels. Diagnostic fields
such as the number of preliminary tests are excluded. The verification
archive gives commands for checking the recorded input sets, trial
orders and tables without either arithmetic library and for rerunning
the algorithms with the recorded software versions.

\section*{Computational methods and availability}
A separate verification archive is available from the authors. 
It contains the solver, comparison programs, raw timing
records and scripts to reconstruct all nine tables. Section~\ref{sec:tests}
describes checks of the arithmetic, halving, recurrence recovery,
projections and labels. The corresponding author can also supply
the ring verification scripts and their field inputs.

\bigskip
\noindent\emph{Use of AI tools.}
OpenAI's ChatGPT (including Codex) assisted with checking mathematical arguments, 
searching the literature, revising the text, writing and running verification
and comparison programs. The authors are responsible for the entire article, including the supplementary sections.

\end{document}